\documentclass[12pt,reqno,a4paper]{amsart}
\usepackage{
    amsmath,  amsfonts, amssymb,  amsthm,   amscd,
    gensymb,  graphicx, comment,  etoolbox, url,
    booktabs, stackrel, mathtools,enumitem, mathdots,  microtype, lmodern,    mathrsfs, graphicx, tikz,  longtable,tabularx, float, tikz, pst-node, tikz-cd, multirow, tabularx, amscd,  bm, array, makecell, diagbox, booktabs,ragged2e, caption, subcaption }
\usepackage{makecell,slashbox}
\usepackage{xcolor}
\usepackage[all]{xy}
\usepackage{graphicx}

\usepackage[utf8]{inputenc}
\usepackage{microtype, fullpage, wrapfig,textcomp,mathrsfs,csquotes,fbb}
\usepackage[colorlinks=true, linkcolor=blue, citecolor=blue, urlcolor=blue, breaklinks=true]{hyperref}
\usepackage[capitalise]{cleveref}

\usepackage{todonotes}
\usetikzlibrary{positioning}
\usetikzlibrary{shapes, arrows.meta, calc}
\usetikzlibrary{arrows}

\newcommand{\mcat}{\catm}

\newtheorem{theorem}{Theorem}[section]

\newtheorem{corollary}[theorem] {Corollary}
\newtheorem{lemma}[theorem]{Lemma}

\newtheorem{proposition}[theorem]{Proposition}

\theoremstyle{definition}
\newtheorem{definition}[theorem]{Definition}
\newtheorem{example}[theorem]{Example}
\newtheorem{remark}[theorem]{Remark}

\newcommand{\TC}{\mathrm{TC}}
\newcommand{\TCm}{\mathrm{TC}^m}
\newcommand{\TCB}{\mathrm{TC}_B}
\newcommand{\TCmB}{\mathrm{TC}^m_B}
\newcommand{\TCmBB}{\mathrm{TC}^{m,B}_B}
\newcommand{\TCnB}{\mathrm{TC}^n_B}
\newcommand{\TCmL}{\mathrm{TC}^m_{B'}}
\newcommand{\XBX}{X \times_B X}

\newcommand{\hdim}{{\sf {hdim}}}
\newcommand{\ct}{\mathrm{cat}}
\newcommand{\ctBB}{\mathrm{cat}^B_B}
\newcommand{\catm}{\mathrm{cat}_m}

\newcommand{\ctB}{\mathrm{cat}^*_{B}}
\newcommand{\ctmB}{\mathrm{cat}^*_{m,B}}
\newcommand{\ctnB}{\mathrm{cat}^*_{n,B}}

\newcommand{\ctmBB}{\mathrm{cat}^B_{m,B}}
\newcommand{\pr}{\mathrm{pr}}
\newcommand{\conn}{\mathrm{conn}}

\newcommand{\id}{\mathrm{id}}
\newcommand{\rr}{\mathbb{R}}
\newcommand{\zclR}{\operatorname{zcl}_R}
\newcommand{\zclBR}{\operatorname{zcl}^B_R}
\newcommand{\supp}{\operatorname{supp}}
\newcommand{\colim}{\operatorname{colim}_n}

\newcommand{\sct}{\mathrm{secat}}
\newcommand{\sctm}{\mathrm{secat}_{m}}

\newcommand{\sctB}{\mathrm{secat}_B}
\newcommand{\sctBB}{\mathrm{secat}^B_B}
\newcommand{\sctmB}{\mathrm{secat}_{m,B}}
\newcommand{\sctmL}{\mathrm{secat}_{m,B'}}
\newcommand{\sctnB}{\mathrm{secat}_{n,B}}
\newcommand{\sctkB}{\mathrm{secat}_{k,B}}

\newcommand{\sctmBB}{\mathrm{secat}^B_{m,B}}
\newcommand{\sctnBB}{\mathrm{secat}^B_{n,B}}

\newcolumntype{x}[1]{>{\centering\arraybackslash}p{#1}}

\begin{document}
\title{Parametrized \lowercase{m}-dimensional sectional category and their related invariants}
\author[R. Singh]{Ramandeep Singh Arora}
\address{Department of Mathematics, Indian Institute of Science Education and Research Pune, India}
\email{ramandeepsingh.arora@students.iiserpune.ac.in}
\email{ramandsa@gmail.com}
\author[G. C. Dutta]{Gopal Chandra Dutta}
\address{Statistics and Mathematics Unit, Indian Statistical Institute, Kolkata-700108, India.}
\email{gdutta670@gmail.com}

\begin{abstract}
We introduce the notion of parametrized $m$-dimensional sectional category and use this framework to define $m$-versions of the parametrized unpointed Lusternik Schnirelmann category and topological complexity in the sense of García-Calcines. We establish fundamental properties of these three invariants, which we collectively call parametrized $m$-invariants, and derive several upper and lower bounds for them. We further extend them to the fibrewise pointed setting and relate the resulting pointed invariants to their unpointed counterparts. We compute several examples of these parametrized $m$-invariants and show that they may differ from the corresponding existing parametrized invariants.
\end{abstract}

\keywords{Fibrewise space, fibrewise homotopy, fibrewise CW-complex, fibrewise pointed CW-complex, parametrized $m$-dimensional sectional category, parametrized $m$-dimensional Lusternik-Schnirelmann category, parametrized $m$-dimensional topological complexity, parametrized pointed $m$-dimensional sectional category}
\subjclass[2020]{55M30, 55R10, 55R25, 55R70, 55S40, 55U35}
\maketitle


\section{Introduction}
Let $p\colon E\to B$ be a fibration. The sectional category, denoted by $\sct(p)$, is the smallest integer $k$ such that $B$ admits an open cover by $k+1$ subsets, each of which admits a strict local section of $p$. This invariant was first introduced by Schwarz \cite{schwarz1961genus} under the name genus and was subsequently developed and renamed by James \cite{James_LS_Category}. Important special cases of sectional category include the Lusternik–Schnirelmann category $\ct(X)$ and the topological complexity $\TC(X)$ of a space $X$. For a path connected topological space $X$, the topological complexity $\TC(X)$ can be interpreted as the sectional category of the free path space fibration $\pi \colon X^I \to X \times X$, defined by $\pi(\gamma) = (\gamma(0), \gamma(1))$, where $X^I$ denotes the free path space endowed with the compact-open topology. This invariant was introduced by Farber \cite{Farber-TC}. On the other hand, for a based space $X$ with a base point $x_0$, let $PX$ denote the space of all paths in $X$ that start at $x_0$. The Lusternik–Schnirelmann category $\ct(X)$ can then be interpreted as the sectional category of the based path space fibration $e_X \colon PX \to X$, defined by $e_X(\gamma) = \gamma(1)$. 

The notion of $m$-dimensional category, denoted by $\ct_m(X)$, was first introduced by Fox \cite{Fox-LS-category}. Schwarz also introduced the notion of the $m$-dimensional genus \cite{schwarz1961genus}, which provides a finite-dimensional approximation to the sectional category. Motivated by this idea, we introduced the $m$-dimensional sectional category of a fibration $p$, denoted by $\sct_m(p)$ in \cite{Arora_Datta_Daundkar_Dutta}. The invariant $\ct_m(X)$ was recovered as a special case of $\sct_m(p)$ in \cite{Arora_Datta_Daundkar_Dutta}. 

The notion of sectional category extends naturally to arbitrary maps by replacing local sections with homotopy sections. A space $X$ over a base space $B$, equipped with a projection map $p_X\colon X\to B$, is called a fibrewise space over $B$. A map $f\colon E\to X$ between fibrewise spaces over $B$ is said to be a fibrewise map if $p_X\circ f = p_E$. The parametrized (fibrewise) sectional category of $f$, denoted by $\sctB(f)$, was introduced by García-Calcines \cite{GC}. It is defined as the least integer $k$ such that $X$ admits a cover by $k+1$ fibrewise open subsets, each of which admits a fibrewise homotopy section of $f$. This invariant provides a natural parametrized (fibrewise) analogue of the classical invariant in homotopy theory and have found applications in the study of parametrized motion-planning problems and related questions \cite{C-F-W, Dutta_Paul_Sau}. The fibrewise analogue of the Lusternik–Schnirelmann category $\ct_B(X)$ of a fibrewise space $X$ over $B$ was introduced by James and Morris \cite{James_Morris_Fibrewise_Category}. However, this invariant was found to be inconvenient in certain contexts. A fibrewise pointed space $X$ over $B$ is a fibrewise space equipped with a section $s_X\colon B\to X$ of the projection $p_X\colon X\to B$. Subsequently, a parametrized unpointed Lusternik–Schnirelmann category, denoted by $\ctB(X)$, was introduced in \cite{Iwase_Sakai_2010} and is defined as the parametrized sectional category of the fibrewise map $s_X$, i.e., $\ctB(X) = \sctB(s_X)$.

The parametrized invariants study topological problems that vary continuously with external conditions, described by a base space $B$. These invariants are proven to be more universal in comparison to the classical invariants; see \cite{C-F-W, MR4689411, GC}. In particular, the classical invariants are recovered from the parametrized ones by taking $B$ to be a point.

The purpose of this paper is to study parametrized versions of the $m$-dimensional invariants discussed in \cite{Arora_Datta_Daundkar_Dutta}. We first introduce the parametrized $m$-dimensional sectional category, denoted by $\sctmB$ and to study its fundamental properties. This invariant extends the theory of $m$-dimensional sectional category to the fibrewise setting and provides a unified framework for parametrized analogues of several classical invariants in homotopy theory. 
In particular, we show in the subsequent sections that the parametrized versions of $m$-dimensional category and $m$-dimensional topological complexity arise as special cases of parametrized $m$-dimensional sectional category $\sctmB$. Moreover, $\sctmB$ is the $m$-dimensional extension of the invariant $\sctB$ introduced in \cite{GC}. Finally, we show that these parametrized $m$-dimensional invariants are bounded above by the corresponding existing parametrized invariants discussed in \cite{MR4689411, GC}.

The paper is organized as follows. Section \ref{sec:preliminaries} recalls the basic notions of fibrewise homotopy theory that will be used throughout the paper.

In Section \ref{sec:parametrized $m$-sectional category}, we introduce the parametrized $m$-dimensional sectional category, denoted by $\sctmB$. We investigate several fundamental properties of this invariant, including homotopy invariance, monotonicity, and a product inequality. We also establish an upper bound that will be used in subsequent sections. Further, we generalize an important classical result of Schwarz \cite[Theorem 4, Chapter III]{schwarz1961genus}, which provides a lower bound for $\sctmB$.

Section \ref{sec:parametrized $m$-category} introduces the parametrized unpointed $m$-dimensional category $\ctmB$ of a fibrewise pointed space. This can be interpreted as the parametrized $m$-dimensional sectional category of the section map associated with the pointed space. Consequently, all properties of the parametrized $m$-dimensional sectional category established in Section \ref{sec:parametrized $m$-sectional category} carry over directly to $\ctmB$. We also determine several relations between $\sctmB$ and $\ctmB$.

Section \ref{sec:parametrized $m$-topological complexity} is devoted to the parametrized $m$-dimensional topological complexity, denoted by $\TCmB$. We establish the fundamental properties of this invariant using the framework of the parametrized $m$-dimensional sectional category developed in Section \ref{sec:parametrized $m$-sectional category}. The invariant $\TCmB$ determines the fibrewise connectivity of the fibrewise space. 
Further, the sequence of values of $\TCmB$ converges to the parametrized topological complexity $\TCB$.
For a fibrewise fibration, we establish a relation among the parametrized $m$-dimensional topological complexity of the total space and the fibre with the parametrized unpointed LS-category of the base space.

In Section \ref{sec:pointed parametrized version}, we extends these results to the fibrewise pointed setting. We first introduce the parametrized pointed $m$-dimensional sectional category, denoted by $\sctmBB$. Using this invariant, we obtain the corresponding generalizations of the remaining invariants and of the relations among them.
We establish a lower bound for the invariant $\sctmBB$ that leads to the bounds for the other invariants in this pointed category.
For fibrewise pointed spaces, the invariants $\sctB$ and $\sctBB$ are not equal in general; see \cite[Theorem 4.1]{GC}. This distinction leads to a counterexample to \cite[Theorem 1.13]{Iwase_Sakai_2010}. In Subsection \ref{subsec:Pointed versus unpointed parametrized version}, we generalize \cite[Theorem 4.1]{GC} to the setting of parametrized $m$-dimensional sectional category and determine the corresponding relations with the associated invariants.

\section{Preliminaries}\label{sec:preliminaries}
In this section, we recall the basic notation, definitions, and fundamental results from fibrewise homotopy theory that will be used throughout the paper. Most of the material presented in this section is drawn from \cite{Daundkar_GarciaCalcines_Homotpic} and \cite{GC}.
For a more detailed exposition of fibrewise homotopy theory, we refer the reader to \cite{C-J} and \cite{M-S}.

Let $B$ be a fixed topological space. 
A \emph{fibrewise space} over $B$ is a pair $(X, p_X)$, where $X$ is a topological space, and $p_X \colon X\rightarrow B$ is a map, commonly referred to as the \emph{projection} of the fibrewise space. 
When there is no risk of confusion, we simply write $X$ for the pair $(X, p_X)$ and refer to $X$ as a fibrewise space over $B$. 
Given two fibrewise spaces $X$ and $Y$, a \emph{fibrewise map (map over $B$)} from $X$ to $Y$ is a map $f \colon X \rightarrow Y$ that satisfies $p_Y \circ f = p_X$.
We denote by $\mathbf{Top}_B$ the category of fibrewise spaces and fibrewise maps between them. 
In this category, the space $B$ with the identity map serves as the final object, while the empty set $\emptyset$, with its unique map to $B$, serves as the initial object.
If $X$ and $Y$ are two fibrewise spaces, their fibrewise product is given by 
$$
    X \times_B Y = \{(x,y) \in X\times Y \mid p_X(x)=p_Y(y)\},
$$ 
which is the pullback of the diagram $Y\xrightarrow[]{p_Y} B\xleftarrow[]{p_X} X$. 
This construction provides the categorical product of $X$ and $Y$ in $\mathbf{Top}_B$.

Let $I$ represent the closed unit interval $[0,1]$ equipped with the standard topology inherited from $\mathbb{R}$. 
The \emph{fibrewise cylinder} of a fibrewise space $X$ is the product space $X \times I$, with the projection given by the composition ${X \times I} \stackrel{\pr_1}{\longrightarrow} X \stackrel{p_X}{\longrightarrow} B$. 
We refer to the fibrewise cylinder of $X$ as $I_B(X)$. 
A \emph{fibrewise homotopy} between two fibrewise maps $f,g\colon X\to Y$, denoted by $f\simeq_B g$, is a map $H\colon I_B(X)\to Y$ such that $H_0 = f, ~H_1 = g$ and $p_Y\circ H_t = p_X$ for all $t\in I$, where $H_t\colon X\to Y$ is defined by $H_t(x)=H(x,t)$ for $x\in X$. The notion of fibrewise homotopy naturally gives rise to the corresponding concept of \emph{fibrewise homotopy equivalence}.

If $X$ is a fibrewise space, consider the pullback in the category $\mathbf{Top}$ of topological spaces and continuous maps:
\begin{equation}
\label{eq:PBX}
\begin{tikzcd}
P_B(X) \arrow[d] \arrow[r] & X^I \arrow[d, "p_{X}^I"] \\
B \arrow[r, "c"]           & B^{I},                  
\end{tikzcd} 
\end{equation}
where $X^I$ and $B^I$ denote the free path spaces equipped with the compact open topology. The map $p_X^I$ is induced by postcomposition with $p_X$; that is, $p_X^I(\gamma):= p_X\circ\gamma$ for each path $\gamma\colon I\to X$. The map $c \colon B\rightarrow B^I$ assigns to each $b\in B$ the constant path $c_b$ at $b$ in $B^I$. 
Thus, $P_B(X)$ has the expression
$$
    P_B(X) 
        = B \times_{B^I}X^I 
        = \{(b,\alpha)\in B\times X^I \mid c_b=p_X\circ \alpha \}
$$
with projection $P_B(X)\rightarrow B$, $(b,\alpha)\mapsto b,$ which is the base change of $p_X^I$ along $c$ in this pullback. 
The space $P_B(X)$ is called the \emph{fibrewise cocylinder} of $X$, or equivalently, the \emph{fibrewise free path space} of $X$.

\begin{remark}\label{prim}
The space $P_B(X)$ admits an alternative description as the space of all paths $\alpha \colon I\rightarrow X$ such that $p_X \circ \alpha$ is constant. Equivalently, $P_B(X)$ consists of paths lying entirely within a fibre of $p_X$.
This description appears in \cite{C-F-W}, where $P_B(X)$ is denoted by $X_B^I$ and referred to as the fibrewise cocylinder.

Further, $P_B(X)$ is fibrewise homotopy equivalent to $X$. Indeed, the fibrewise map $\gamma_X \colon X \rightarrow P_B(X),\, x \mapsto (p_X(x),c_x)$, is a fibrewise homotopy equivalence, with homotopy inverse $\gamma'_X \colon P_B(X)\rightarrow X$ given by $\gamma'_X(b,\alpha) = \alpha (0)$. Thus, $P_B(X)\simeq_B X$.
\end{remark}

The fibrewise cylinder and fibrewise cocylinder constructions give rise to functors $I_B,P_B \colon \mathbf{Top}_B \rightarrow \mathbf{Top}_B$.
Associated with the functor $I_B$ there are straightforwardly defined natural transformations $i_0,i_1 \colon X\rightarrow I_B(X)$ and $\rho \colon I_B(X)\rightarrow X$. 
Similarly, associated with $P_B$ there are natural transformations $d_0,d_1 \colon P_B(X)\rightarrow X$ and $c \colon X\rightarrow P_B(X)$. 
Moreover, $(I_B,P_B)$ is an \emph{adjoint pair} in the sense of Baues (see \cite[p.29]{B}).

A \emph{fibrewise fibration} is a fibrewise map $p \colon E\rightarrow Y$ satisfying the homotopy lifting property with respect to any fibrewise space, i.e., given any commutative diagram of solid arrows in $\mathbf{Top}_B$
$$
\begin{tikzcd}
Z \arrow[r, "f"] \arrow[d, "i_0"']        & E \arrow[d, "p"] \\
I_B(Z) \arrow[r, "H"'] \arrow[ru, dotted] & Y               
\end{tikzcd}
$$
the dotted arrow exists in $\mathbf{Top}_B$ making the entire diagram commutative.
As the functor $I_B$ is left adjoint to the functor $P_B$ it is easy to check that, actually,
fibrewise fibrations are precisely the internal fibrations in $\mathbf{Top}_B$ with respect to $P_B.$
Therefore, $\mathbf{Top}_B$ together with $P_B$ the fibrewise cocylinder is a $P$-category in the sense of Baues \cite[p.31, Prop (4.6)]{B}.

If $p:E\rightarrow Y$ is a fibrewise map that is an ordinary Hurewicz fibration, then $p$ is also a fibrewise fibration. However, the converse does not hold in general. Indeed, for any fibrewise space $X$ over $B$, the projection $p_X\colon X\to B$ is always a fibrewise fibration, although it need not be a Hurewicz fibration in the ordinary sense.

\begin{remark}
From the general axiomatic theory of a $P$-category, if $X$ is any fibrewise space, then the fibrewise map
$\Pi =(d_0,d_1):P_B(X)\rightarrow X\times _B X,$ defined by $(b,\alpha )\mapsto (\alpha (0),\alpha (1))$,
is always a fibrewise fibration, which is not necessarily a Hurewicz fibration.
Nevertheless, we point out that when the projection $p_X:X\rightarrow B$ is a Hurewicz fibration, one can check that $\Pi :P_B(X)\rightarrow X\times _B X$ is also a Hurewicz fibration. This can be checked by simply considering the co-gluing theorem for Hurewicz fibrations in $\mathbf{Top}$ (see, for instance, the dual part of \cite[Chapter II, Lemma 1.2 (a)]{B}).
\end{remark}

A fibrewise map $j \colon A\rightarrow X$ over $B$ is said to be a \emph{fibrewise cofibration} if it satisfies the Homotopy Extension Property. 
That is, for any fibrewise map $f \colon X\rightarrow Y$ and any fibrewise homotopy $H:I_B(A)\rightarrow Y$ such that $H\circ i_0=f\circ j,$ there exists a fibrewise homotopy $\widetilde{H} \colon I_B(X)\rightarrow Y$ such that $\widetilde{H}\circ i_0=f$ and $\widetilde{H}\circ I_B(j)=H$
\[
\begin{tikzcd}
A \arrow[d, "j"'] \arrow[r, "i_0"]               & I_B(A) \arrow[d, "H"] \arrow[rdd, "I_B(j)", bend left, shift left] &                                             \\
X \arrow[r, "f"] \arrow[rrd, "i_0"', bend right] & Y                                                                  &                                             \\
                                                 &                                                                    & I_B(X) \arrow[lu, "\widetilde{H}"', dotted]
\end{tikzcd}
\]

As is known, fibrewise cofibrations are cofibrations in the usual
sense. Therefore, without loss of generality, we can consider fibrewise cofibrations as inclusions $A\hookrightarrow X$.
The pair $(X,A)$ is then called \emph{fibrewise cofibred pair}. Similarly, fibrewise cofibrations are precisely the internal cofibrations in $\mathbf{Top}_B$ with respect to $I_B$.
Hence, $\mathbf{Top}_B$ together with $I_B$, the fibrewise cylinder, is an $I$-category in the sense of Baues \cite[p.31, Prop (4.6)]{B}.

In fact, if $fib_B,$ $\overline{cof}_B$ and $he_B$ denote the classes of fibrewise fibrations, closed fibrewise cofibrations (equivalently, closed fibrewise cofibred pairs), and fibrewise homotopy
equivalences, respectively, then the category $\mathbf{Top}_B$ together with the classes of $\overline{cof}_B,$ $fib_B$ and $he_B$ has an IP-category structure in the sense of Baues \cite{B}. Moreover, the category $\mathbf{Top}_B$ with the classes $\overline{cof}_B,$ $fib_B$ and $he_B$ has a proper closed model category structure in the sense of Quillen \cite{GC,M-S}.

\subsection{Fibrewise CW-complex \cite{M-S}}
A \emph{fibrewise CW-complex (CW-complex over $B$)} is a CW-complex $X$ equipped with a continuous map $p_X\colon X\to B$.
Equivalently, it can be constructed inductively as follows. The $0$-skeleton
$X_0$ is taken to be a disjoint union of points over $B$. For each $n\geq 1$, the $n$-skeleton $X_n$ is obtained from $X_{n-1}$ by attaching $n$-dimensional cells $D^n$ over $B$ along attaching maps over $B$, defined on the corresponding boundary spheres $S^{n-1}$ over $B$. Thus, $X$ is obtained as the union of its skeleta
$X=\displaystyle\bigcup_{n\geq 0}X_n$.

A \emph{fibrewise pointed space (ex-space)} over $B$ is a triple $(s_X, X, p_X)$, where $(X, p_X)$ is a fibrewise space over $B$ and $s_X \colon B \to X$ is a section of $p_X$, meaning $p_X \circ s_X = \id_B$. 
For simplicity, we will refer to the fibrewise pointed space $(s_X, X, p_X)$ as $X$, unless clarity requires otherwise.  
Given fibrewise pointed spaces $X$ and $Y$, a \emph{fibrewise pointed map (ex-map)} $f \colon X \to Y$ is a fibrewise map such that $f \circ s_X = s_Y$.

The category of fibrewise pointed spaces and fibrewise pointed maps over $B$ will be denoted by $\mathbf{Top}(B)$. 
Note that the space $B$, together with the identity map, serves as the zero object, making $\mathbf{Top}(B)$ a pointed category. 
Moreover, any subspace $A \subseteq X$ containing the image of the section, that is, $s_X(B) \subseteq A$, inherits a fibrewise pointed space structure from $X$. In this case, the inclusion map$A \hookrightarrow X$ is a fibrewise pointed map. Such a subspace $A$ is called a \emph{fibrewise pointed subset} of $X$.

Let $X$ and $Y$ be fibrewise pointed spaces over $B$. The fibrewise wedge of $X$ and $Y$, denoted by $X\vee_B Y$ is defined as the coproduct of $X$ and $Y$ in the category $\mathbf{Top}(B)$. It is obtained as the pushout of the diagram $X\xleftarrow[]{s_X} B\xrightarrow[]{s_Y} Y$. Thus, the fibrewise wedge fits into the following pullback diagram:
\begin{equation}\label{eq:fibrewise wedge}
\xymatrix@R=1.0cm@C=1.2cm{
	B \ar[r]^{s_X}      \ar[d]_{s_Y}         & X \ar[d]_{\iota_1} \ar@/^1pc/[rdd]^{\iota_X}   \\
	Y \ar[r]^{\iota_2} \ar@/_1pc/[rrd]_{\iota_Y} & X\vee_B Y \ar@{-->}[rd]^{\iota}             \\
	&                                   & X\times_B Y,
}
\end{equation}
where the canonical maps $\iota_1\colon X\to X\vee_B Y$ and $\iota_2\colon Y\to X\vee_B Y$ are defined as follows $$\iota_1(x):= \big(x,s_Y(p_X(x))\big)~ \text{ for } x\in X \quad \text{ and } \quad \iota_2(y):= \big(s_X(p_Y(y)),y\big) ~\text{ for } y\in Y.$$ Therefore, the map $\iota$ is defined by the universal property of pushout. Hence, the fibrewise wedge can be realized as the following subspace of the fibre product $X\times_B Y$: $$X\vee_B Y = \big(X\times_B s_Y(B)\big)\cup \big(s_X(B)\times_B Y\big),$$ 
where $X\times_B s_Y(B) = \big\{(x, s_Y(p_X(x)): x\in X\big\}, ~s_X(B)\times_B Y = \big\{(s_X(p_Y(y)), y): y\in Y\big\}$.

\subsection{Fibrewise Pointed CW-complex \cite{M-S}}\label{def:fibrewise pointed CW-complex}
For a fibrewise pointed space (or ex-space) $X$ over $B$, a CW-complex structure is constructed inductively. We begin with $X_0$ to be a wedge over $B$ of “ex-points” $*\sqcup B$ over $B$ and construct $X_n$ from $X_{n-1}$ by attaching cells $D^n \sqcup B$ over $B$ along attaching fibrewise pointed maps (ex-maps) defined on $S^{n-1}\sqcup B$.

For any fibrewise pointed space $X$, we can define its \emph{fibrewise pointed cylinder} as the pushout:
$$
\xymatrix{
{B \times I} \ar[r]^{\pr_1} \ar[d]_{s_X \times \id_I} & {B} \ar[d] \\
{X \times I} \ar[r]  & {I_B^B(X)}. }
$$
The projection $I_B^B(X) \to B$ is naturally induced by the pushout property, with the section given by the vertical map $B \to I_B^B(X)$. 
This pointed cylinder functor gives rise to the notion of \emph{fibrewise pointed homotopy} between fibrewise pointed maps, denoted by $\simeq_B^B$. 
A fibrewise pointed homotopy $F \colon I_B^B(X) \to Y$ between two fibrewise pointed maps $f,g\colon X\to Y$ is a homotopy satisfying $F_0 =f, ~F_1=g$ together with $p_Y\circ F_t = p_X$ and $F_t\circ s_X = s_Y$ for all $t\in I$. Equivalently, a fibrewise homotopy $F\colon I_B(X) \to Y$ is fibrewise pointed if and only if $F_t\circ s_X = s_Y$ for all $t \in I$. 
The notion of \emph{fibrewise pointed homotopy equivalence} follows naturally.

We can also define $P_B^B(X) = B \times_{B^I} X^I = \{(b, \alpha) \in B \times X^I \colon c_b = p_X\circ \alpha\}$, which is the fibrewise space $P_B(X)$ together with the section $(\id_B, c\circ s_X)\colon B \to P_B^B(X)$, induced by the pullback property. 
There are functors $I_B^B, P_B^B \colon \mathbf{Top}(B) \to \mathbf{Top}(B)$, along with natural transformations $i_0, i_1: X \to I_B^B(X)$, $\rho \colon I_B^B(X) \to X$, and $d_0, d_1 \colon P_B^B(X) \to X$, $c: X \to P_B^B(X)$. 
Moreover, $(I_B^B, P_B^B)$ forms an adjoint pair in the sense of Baues.

Using these functors, we define the notions of \emph{(closed) fibrewise pointed cofibration} and \emph{fibrewise pointed fibration}, characterized by the usual Homotopy Extension Property and Homotopy Lifting Property in $\mathbf{Top}(B)$, respectively. 
Furthermore, $\mathbf{Top}(B)$ has both $I$-category and $P$-category structures as defined by Baues (\cite[p.31]{B}).

Every fibrewise map that is a fibrewise cofibration is also a fibrewise pointed cofibration. Similarly, any fibrewise fibration is a fibrewise pointed fibration.
However, as noted by May and Sigurdsson in \cite[p.82]{M-S}, the converses are not generally true, even in the simple case where $B$ is a point.  

Nevertheless, we can consider a suitable subcategory of $\mathbf{Top}(B)$ where the notions of fibrewise and fibrewise pointed cofibrations, fibrewise and fibrewise pointed fibrations, as well as fibrewise and fibrewise pointed homotopy equivalences coincide. This enables a more unified treatment of these concepts within the chosen subcategory.

A \emph{fibrewise well-pointed} space is a fibrewise pointed space $X$ such that the section $s_X \colon B \to X$ is a closed fibrewise cofibration. 
Let $\mathbf{Top}_w(B)$ denote the full subcategory of $\mathbf{Top}(B)$ consisting of fibrewise well-pointed spaces. 

\begin{proposition}[{\cite[Proposition 3.3]{GC}}]\label{prop:fibrewise pointed map_fibrewise pointed fibration}  
Let $f \colon X \to Y$ be a fibrewise pointed map between fibrewise well-pointed spaces over $B$. 
Then
\begin{enumerate}  
\item[(i)] $f$ is a fibrewise pointed fibration if and only if it is a fibrewise fibration.  
\item[(ii)] If $f$ is a closed map, then $f$ is a fibrewise pointed cofibration if and only if it is a fibrewise cofibration.  
\item[(iii)] $f$ is a fibrewise pointed homotopy equivalence if and only if it is a fibrewise homotopy equivalence.  
\end{enumerate}  
\end{proposition}

Although $\mathbf{Top}_w(B)$ is not closed under finite limits and colimits and, therefore, cannot form a model category, the following result suffices for our homotopical framework. 

\begin{proposition}[{\cite[Proposition 3.2]{GC}}]
\label{important2}  
The category $\mathbf{Top}_w(B)$ is closed under pullbacks of fibrewise pointed maps that are fibrewise fibrations. Likewise, it is closed under pushouts of fibrewise pointed maps that are closed fibrewise cofibrations.  
\end{proposition}

Taking the two propositions above into account, it follows that $\mathbf{Top}_B$ induces cofibration and fibration category structures on $\mathbf{Top}_w(B)$ in the sense of Baues.

\section{Parametrized $m$-sectional category}
\label{sec:parametrized $m$-sectional category}

The parametrized sectional category, also viewed as the fibrewise sectional category, was introduced by García-Calcines \cite{GC} to find the local fibrewise homotopy sections of a fibrewise map. In this section, we introduce its $m$-dimensional analogue, motivated by the $m$-sectional category of Schwarz \cite{schwarz1961genus}. We then study how this invariant varies with $m$ and how it is related to the connectivity of the map.

\begin{definition}\label{def:sctmB}
Let $f \colon X \to Y$ be a fibrewise map over $B$. 
The \emph{parametrized $m$-dimensional sectional category} of $f$, denoted by $\sctmB(f)$, is the smallest integer $k$ for which $Y$ admits an open cover $\{V_0,\ldots, V_k\}$, where each $V_i$ has the following property:  for any fibrewise map $q\colon Q \to V_i$ from a fibrewise CW-complex $Q$ of dimension $m$ to $V_i$, there exists a fibrewise map $s \colon Q\to X$ such that
\begin{equation}\label{eqdef:sctmB}
f\circ s\simeq_B \iota_i \circ q,  
\end{equation}
where $\iota_i \colon V_i \hookrightarrow Y$ is the inclusion map. The following diagram is fibrewise homotopy commutative
\[
\begin{tikzcd}
                                                         &                                 & X \arrow[d, "f"] \\
Q \arrow[rru, "s", dashed, bend left=20] \arrow[r, "q"'] & V_i \arrow[r, "\iota_i"', hook] & Y.              
\end{tikzcd}
\]
If no such $k$ exists, then we set $\sctmB(f) = \infty$. We refer to $\sctmB(f)$ simply as the parametrized $m$-sectional category of $f$.
\end{definition}


\begin{remark}
\label{rmk:fibrewise map}
Let $g\colon A \to Y$ be a map from an ordinary topological space $A$ to a fibrewise space $Y$ over $B$, with projection $p_Y\colon Y\to B$. Then $A$ inherits a fibrewise structure over $B$ via the composite map $p_Y\circ g\colon A\to B$, with respect to which $g$ becomes a fibrewise map. In particular, every subset of $Y$ inherits a natural fibrewise structure via its inclusion into $Y$. This is the fibrewise structure considered on the open subsets $V_i$ of $Y$ in the definition above.
\end{remark}

\begin{remark}\label{rmk:equal_def_secat_homotopy_strict}
If $f\colon X\to Y$ is a fibrewise fibration, then the definition of parametrized $m$-sectional category $\sctmB(f)$ can be refined by requiring the diagram above to be strictly commutative; that is,
\begin{equation}\label{eq:def_sctmB_fibrewise fibration}
f\circ s = \iota_i \circ q.  
\end{equation}
For fibrewise fibrations, this formulation is equivalent to the original definition in \eqref{eqdef:sctmB}. Consequently, either one may be used in this setting.

\noindent Moreover, if $B = \{\ast\}$, then the parametrized $m$-sectional category $\sctmB(f)$ in Definition \ref{def:sctmB} reduces to the usual $m$-sectional category $\sctm(f)$. In this setting, all spaces and maps involved are considered in the category $\mathbf{Top}$, and the corresponding diagram is required to commute up to homotopy; that is, 
\begin{equation}\label{eq:def_sctm}
f\circ s\simeq \iota_i\circ q.  
\end{equation}
In \cite{Arora_Datta_Daundkar_Dutta}, we introduced the invariant $\sctm(f)$ for Hurewicz fibrations in the category $\mathbf{Top}$. The present definition extends this invariant from Hurewicz fibrations to arbitrary maps.
\end{remark}

\begin{lemma}
\label{lem:sctmB homotopy pullback}
Let $f\colon X\to Y$ be a fibrewise map.
\begin{enumerate}
\item If $g\colon X\to Y$ is a fibrewise map such that $g\simeq_B f$, then 
$$
    \sctmB(f) = \sctmB(g) ~\text{ for } m\geq 1.
$$ 

\item If $h\colon X'\to Y'$ is a fibrewise homotopy pullback of the map $f$ along some fibrewise map $\phi\colon Y'\to Y$, then 
$$
    \sctmB(h)\leq \sctmB(f)~~\text{ for } m\geq 1.
$$
\end{enumerate}
\end{lemma}

\begin{proof}
(1) This follows immediately from Definition \ref{def:sctmB}. 

(2) Let $V$ be an open subset of $Y$ associated with $\sctmB(f)$. 
Suppose $q\colon Q\to \phi^{-1}(V)$ is a fibrewise map from a fibrewise CW-complex $Q$ of dimension $m$. 
Then there exists a fibrewise map $s\colon Q\to X$ such that $f\circ s\simeq_B \phi\circ \iota\circ q$.
\begin{equation}
\label{diag:inequality_homotopy pullback}
\begin{tikzcd}
                                                                                     &                                        & X' \arrow[r] \arrow[d, "h"'] & X \arrow[d, "f"] \\
Q \arrow[r, "q"'] \arrow[rru, "s'", dotted] \arrow[rrru, "s", bend left, shift left] & \phi^{-1}(V) \arrow[r, "\iota"', hook] & Y' \arrow[r, "\phi"']        & Y               
\end{tikzcd}
\end{equation}
By the universal property of the homotopy pullback, there exists a map $s'\colon Q\to X'$ such that $h\circ s'\simeq_B \iota\circ q$. 
It follows that the open subset $\phi^{-1}(V)$ of $Y'$ is associated with $\sctmB(h)$. This completes the proof.
\end{proof}

\begin{remark}
\label{inequality sctmB two maps}
In particular, when $f\colon X\to Y$ is a fibrewise fibration, we take $X'$ to be the actual fibrewise pullback in Diagram \ref{diag:inequality_homotopy pullback}. In that case, all the maps in the diagram are stricly commutative.
\end{remark}

Recall that \emph{paramterized sectional category} \cite{GC} of a fibrewise map $f \colon X \to Y$, denoted by $\sctB(f)$, is the least non-negative integer $k$ such that $Y$ admits an open cover $\{ V_0, \dots, V_k\}$, where each $V_i$ admits a fibrewise homotopy section $s'\colon V_i \to X$ of $f$, that is, $f \circ s' \simeq_B \iota_i$, where $\iota_i\colon V_i \hookrightarrow Y$ is the inclusion map.

\begin{proposition}
\label{prop:bound_sctmB}
Let $f\colon X\to Y$ be a fibrewise map. 
Then 
$$
    \sctm(f)\leq \sctmB(f)\leq \sctB(f) ~\text{ for } m\geq 1.
$$
\end{proposition}

\begin{proof}
Let $V$ be an open subset of $Y$ related to $\sctB(f)$. Then $V$ admits a fibrewise homotopy section $s'\colon V\to X$ of $f$, that is $f\circ s'\simeq_B \iota$, where $\iota\colon V\to Y$ is the inclusion map.
If $q\colon Q\to V$ is a fibrewise map from a fibrewise CW-complex $Q$ of dimension $m$, then $s = s' \circ q \colon Q \to X$ is a fibrewise map satisfying $f \circ s \simeq_B \iota \circ q$.
Thus, $V$ is also associated to $\sctmB(f)$, and hence $\sctmB(f) \leq \sctB(f)$.

For other inequality, assume that $W$ is an open subset of $Y$ associated to $\sctmB(f)$. Let $Q'$ be a CW-complex of dimension $m$, and consider a map $q'\colon Q'\to W$. By Remark \ref{rmk:fibrewise map}, both $W$ and $Q'$ inherit natural fibrewise space structures over $B$, with respect to which $q'\colon Q'\to W$ is a fibrewise map. Moreover, $Q'$ retains the structure of a fibrewise CW-complex. Indeed, for each $n\leq m$, the characteristic map $\Phi\colon D^n\to Q'$ extending the attaching map $\varphi\colon S^{n-1}\to Q'_{n-1}$ is compatible with the fibrewise structures over $B$. Thus, the spaces $D^n, S^{n-1}$, as well as the attaching map $\varphi$, inherit fibrewise structures over $B$. Therefore, there exists a fibrewise section $s''\colon Q' \to X$ such that $f\circ s''\simeq_B \iota\circ q'$, where $\iota\colon W\hookrightarrow Y$ is the inclusion map. 
Thus, $f\circ s''\simeq \iota\circ q'$, and it follows that $W$ is also related to $\sctm(f)$. This completes the proof.

\end{proof}

The following proposition establishes the monotonicity of the parametrized $m$-sectional category.

\begin{proposition}\label{prop:monotonicity_parametrized sctmB}
Let $f\colon X\to Y$ be a fibrewise map. 
If $m\geq n$, then 
$$
    \sctmB(f) \geq \sctnB(f).
$$
\end{proposition}

\begin{proof}
Suppose that $V$ is an open subset of $Y$ associated with $\sctmB(f)$. 
Let $q \colon Q \to V$ be a fibrewise map from a fibrewise CW-complex $Q$ of dimension $n$ over $B$ and $n\leq m$. 
Then $q'\colon Q\vee S^m\to V$ is the map obtained by precomposing $p_1\colon Q\vee S^m\to Q$ with the map $q$, where $p_1$ is the first coordinate projection map. 
By an argument analogous to the proof of Proposition \ref{prop:bound_sctmB}, $Q\vee S^m$ inherits a fibrewise CW-complex structure of dimension $m$ and $q'\colon Q\vee S^m\to V$ is a fibrewise map.
Hence, there exists a fibrewise map $s\colon Q\vee S^m\to X$  such that $f\circ s\simeq_B \iota\circ q'$, where $\iota\colon V \hookrightarrow Y$ is the inclusion map. 
This implies that $f\circ s\circ \iota_1\simeq_B \iota\circ q'\circ \iota_1$, where $\iota_1\colon Q \hookrightarrow Q\vee S^m$ is the inclusion map. 
Therefore, the fibrewise map $s\circ \iota_1\colon Q\to X$ satisfies $f\circ (s\circ \iota_1)\simeq_B \iota\circ q$. It follows that the open subset $V$ is also related to $\sctnB(f)$, and therefore $\sctmB(f)\geq \sctnB(f).$
\end{proof}

Recall that a fibrewise space $X$ is called \emph{fibrant} if the projection map $p_X \colon X \to B$ is a Hurewicz fibration. 
The following theorem, which is the $m$-analogue of \cite[Theorem 2.10]{GC}, states that the parametrized $m$-sectional category and the $m$-sectional category of a fibrewise map between fibrant spaces are equal.

\begin{theorem}\label{thm:relation_sctmB_sctm}
Let $f\colon X\to Y$ be a fibrewise map between fibrant spaces $X$ and $Y$. 
Then 
$$
    \sctmB(f) = \sctm(f).
$$
\end{theorem}

\begin{proof}
The inequality $\sctm(f)\leq \sctmB(f)$ follows from Proposition \ref{prop:bound_sctmB}.

We now show the reverse inequality $\sctmB(f)\leq \sctm(f)$. 
Suppose $V$ is an open subset of $Y$ associated with $\sctm(f)$. Let $q \colon Q \to V$ be a fibrewise map from a fibrewise CW-complex $Q$ of dimension $m$.
The map $f\colon X\to Y$ factors through its mapping fibre $N_f$, giving rise to the following strictly commutative right triangular diagram (see \cite[Chapter 7, Section 3]{may1999concise}):
\begin{equation}
\label{eq:fibration replacement}
\begin{tikzcd}
                                                         &                             & N_f \arrow[d, "\rho"'] & X \arrow[ld, "f"] \arrow[l, "\upsilon"'] \\
Q \arrow[r, "q"'] \arrow[rru, "s", dotted, bend left=20] & V \arrow[r, "\iota"', hook] & {Y,}                   &                                         
\end{tikzcd}
\end{equation}
where $\rho\colon N_f\to Y$ is a Hurewicz fibration and $\upsilon$ is a homotopy equivalence.
Since $\upsilon$ is a homotopy equivalence, it follows that $\sctm(f) = \sctm(\rho)$. Therefore, the subset $V$ is also associated with $\sctm(\rho)$.
Moreover, $Q$ is also a CW-complex of dimension $m$. Hence, there exists a map $s \colon Q\to N_f$ such that $\rho\circ s = \iota\circ q$, where $\iota \colon V \hookrightarrow Y$ is the inclusion map.
Using this strict equality, we conclude that the section $s\colon Q\to N_f$ is also a fibrewise map. 

Note that $p_Y \circ \rho\colon N_f\to B$ is also a Hurewicz fibration, and hence $N_f$ is a fibrant space as well.
Since $\upsilon \colon X \to N_f$ is a homotopy equivalence, and $p_X, p_Y \circ \rho$ are fibrations such that $(p_Y\circ \rho)\circ v = p_X$, it follows from \cite[Chapter 7, Section 5]{may1999concise} that $\upsilon$ is indeed a fibrewise homotopy equivalence. 
If $\upsilon^{-1}$ is a fibrewise homotopy inverse of $\upsilon$, then
$$
    f\circ (\upsilon^{-1}\circ s) 
        = \rho\circ \upsilon\circ (\upsilon^{-1}\circ s) 
        = \rho\circ (\upsilon\circ\upsilon^{-1})\circ s
        \simeq_B \rho\circ s 
        = \iota\circ q.
$$ 
Hence, $\upsilon^{-1}\circ s\colon Q\to X$ is a fibrewise map such that $ f\circ (\upsilon^{-1}\circ s) \simeq_B \iota \circ q$. 
It follows that the open subset $V$ of $Y$ is related to $\sctmB(f)$. 
Consequently, $\sctmB(f)\leq  \sctm(f)$. This completes the proof.
\end{proof}

\begin{lemma}
\label{lem:inequality between two bases}
Let $f\colon X\to Y$ be a fibrewise map over $B$. 
Suppose $B'\subset B$ is a proper subset of $B$, and let $X' = (p_X)^{-1}(B')$ and $Y' =(p_Y)^{-1}(B')$.
If $f':= f|_{X'}\colon X'\to Y'$, then 
$$
    \sctmL(f')\leq \sctmB(f).
$$
\end{lemma}

\begin{proof}
The space $X'$ is the pullback of the projection map $p_X\colon X\to B$ along the inclusion map $\iota\colon B'\hookrightarrow B$, as represented by the outer rectangle in the diagram. 
Similarly, the lower square is the pullback of the projection map $p_Y$ along the inclusion map $\iota\colon B'\hookrightarrow B$. 
Hence, by the universal property of the pullback, there is a commutative diagram:
\[
\begin{tikzcd}
X' \arrow[d, "f'"] \arrow[r, hook] \arrow[dd, "p_{X'}"', bend right=45] & X \arrow[d, "f"'] \arrow[dd, "p_X", bend left=45] \\
Y' \arrow[d, "p_{Y'}"] \arrow[r, hook]                                  & Y \arrow[d, "p_Y"']                               \\
B' \arrow[r, "\iota", hook]                                             & B                                                
\end{tikzcd}
\]
Since both the lower square and the outer rectangle are pullback diagrams, the upper square is also a pullback diagram \cite{Hirschhorn_Model_Category}. 
Therefore, applying Lemma \ref{lem:sctmB homotopy pullback} to the upper pullback diagram, we obtain $\sctmB(f')\leq \sctmB(f)$. 
On the other hand, by the construction of $f'$ and injectivity of $\iota$, we have $\sctmL(f')\leq \sctmB(f')$. 
Consequently, we obtain the desired result.
\end{proof}
  
\begin{remark}
The previous lemma holds for any injective map $h\colon B'\to B$ in the following sense.
Let $f\colon X\to Y$ be a fibrewise map over $B$. 
Let $X'$ and $Y'$ be pullbacks of $p_X$ and $p_Y$, respectively, along the map $h$. 
By the universal property of pullback, we have a map $f' \colon X' \to Y'$ over $B'$ induced by $f\colon X\to Y$. Then
$$
    \sctmL(f') \leq \sctmB(f).
$$
\end{remark}

\begin{proposition}
\label{prop:sctmB of map with fibre}
Let $f\colon X\to Y$ be a fibrewise map. 
Then, for each $b\in B$, the induced map on the fibres $f_b\colon X_b\to Y_b$ satisfies 
$$
    \sctm(f_b)\leq \sctmB(f)
$$ 
for $m\geq 1$. 
In addition, for every $b\in B$, we have $\sct(f_b)\leq \sctB(f)$.
\end{proposition}

\begin{proposition}
\label{prop:homotopy invariance_sctmB}
Let $f\colon X\to Y$ and $f'\colon X'\to Y'$ be fibrewise maps. 
If the maps $\phi\colon X\to X'$ and $\psi\colon Y\to Y'$ are fibrewise homotopy equivalences such that $\psi\circ f \simeq_B f'\circ \phi$, then 
$$
    \sctmB(f) = \sctmB(f').
$$  
\end{proposition}

\begin{proof}
Let $V'$ be an open subset of $Y'$ associated with $\sctmB(f')$, and let $q\colon Q\to \psi^{-1}(V')$ be a fibrewise map from a fibrewise CW-complex $Q$ of dimension $m$ . 
Since the composition $\psi\circ \iota\circ q\colon Q\to Y'$ factors through $V'$, there exists a fibrewise map $s'\colon Q\to X'$ such that $f'\circ s'\simeq_B \psi\circ \iota\circ q$
\[
\begin{tikzcd}
                                                                 &                                         & X \arrow[d, "f"] \arrow[r, "\phi"] & X' \arrow[d, "f'"] &                     &                                               \\
Q \arrow[rru, "\phi^{-1}\circ s'", bend left=15] \arrow[r, "q"'] & \psi^{-1}(V') \arrow[r, "\iota"', hook] & Y \arrow[r, "\psi"']               & Y'                 & V' \arrow[l, hook'] & Q \arrow[l] \arrow[llu, "s'"', bend right=15]
\end{tikzcd}
\]
where $\iota \colon \psi^{-1}(V) \to Y$ is the inclusion map. 
By the given assumption $f'\circ \phi\simeq_B \psi\circ f$, we have
$$
    f'\circ s'
        \simeq_B f'\circ \phi\circ \phi^{-1}\circ s' 
        \simeq_B \psi\circ f\circ \phi^{-1}\circ s',
$$ 
where $\phi^{-1}$ is a fibrewise homotopy inverse of $\phi$.
Hence, we obtain $\psi\circ \iota\circ q\simeq_B \psi\circ f\circ \phi^{-1}\circ s'$ and therefore, $\iota\circ q\simeq_B f\circ (\phi^{-1}\circ s')$. 
It follows that $\psi^{-1}(V')$ is an open subset of $Y$ associated with $\sctmB(f)$.
Consequently, $\sctmB(f)\leq \sctmB(f')$.
Similarly, we get the other side inequality.
\end{proof}

\begin{proposition}
\label{prop:product inequality_sctmB}
Suppose $Y$ and $Y'$ are normal spaces. 
If $f\colon X\to Y$ and $g\colon X'\to Y'$ are fibrewise maps, then 
$$
    \sctmB(f\times_B g)\leq \sctmB(f)+\sctmB(g).
$$
where $f \times_B g \colon X \times_B X' \longrightarrow Y \times_B Y'$ is the map induced by $f$ and $g$ on fibre products given by
$$
    (f\times_B g)(x,x') = (f(x),g(x'))
$$
for all $(x,x') \in X \times_B X'$. 
\end{proposition}

\begin{proof} 
Assume that $\sctmB(f) = k$ and $\sctmB(g) = l$. Let $\mathcal{U}=\{U_0,\ldots,U_k\}$ be an open cover of $Y$ related to $\sctmB(f)$ and $\mathcal{V}=\{V_0,\ldots,V_l\}$ be an open cover of $Y'$ related to $\sctmB(g)$. Using the same argument as in the proof of \cite[Lemma 4.3]{oprea2011mixing}, we may extend $\mathcal{U}$ to a $(k+1)$ cover $\mathcal{U}'=\{U_0,\ldots,U_{k+l}\}$ and $\mathcal{V}$ to a $(l+1)$ cover $\mathcal{V}'=\{V_0,\ldots,V_{k+l}\}$. Moreover, the extended covers $\mathcal{U}'$ and $\mathcal{V}'$ are still associated with $\sctmB(f)$ and $\sctmB(g)$, respectively. 
Therefore, the collection $\mathcal{W}=\{W_0,\ldots, W_{k+l}\}$ is an open cover of $Y\times_B Y'$, where $W_i:= U_i\times_B V_i$ for $i=0,\ldots, k+l$. 

Let $q\colon Q\to W_i$ be a map from a fibrewise CW-complex $Q$ of dimension $m$. Then the map $p_{U_i}\circ q\colon Q\to U_i$ induces a section map $s\colon Q\to X$ such that $f\circ s\simeq_B \iota_{U_i}\circ p_{U_i}\circ q$, where $p_{U_i}\colon W_i\to U_i$ is the projection map and $\iota_{U_i}\colon U_i\to Y$ is the inclusion map. Similarly, the map $p_{V_i}\circ q\colon Q\to V_i$ induces a section map $s'\colon Q\to X'$ satisfying $g\circ s'\simeq_B \iota_{V_i}\circ p_{V_i}\circ q$, where $p_{V_i}\colon W_i\to V_i$ is the projection map and $\iota_{V_i}\colon V_i\to Y'$ is the inclusion map. Now, define $\bar{s}:= (s\times_B s')\circ \Delta$, where $\Delta\colon Q\to Q\times_B Q$ denotes the diagonal map. This implies that $(f\times_B g)\circ \bar{s}\simeq_B \iota_{W_i}\circ q$, where $\iota_{W_i}\colon W_i\to Y\times_B Y'$ is the inclusion map, defined as $\iota_{W_i}:= \iota_{U_i}\times_B \iota_{V_i}$. Therefore, the open cover $\mathcal{W}$ is related to $\sctmB(f\times_B g)$. Consequently, $\sctmB(f\times_B g) \leq k+l = \sctmB(f)+\sctmB(g)$.
\end{proof}

\subsection{Bounds on Parametrized $m$-Sectional Category}
\hfill\\ 
\vspace{-0.7em}

We now establish upper and lower bounds for the parametrized $m$-sectional category. In particular, we show that the parametrized $m$-sectional category is bounded above by the $m$-dimensional category. Recall that the notion of the $m$-dimensional category, denoted by $\mcat(X)$, as an approximating invariant for the Lusternik–Schnirelmann category of a topological space $X$ introduced by Fox \cite{Fox-LS-category}. It is defined as the least non-negative integer $k$ for which there exists an open cover $\{U_0,\ldots,U_k\}$ of $X$ such that, for each $i$, the composition $P\to U_i\to X$ is nullhomotopic for every \(m\)-dimensional CW-complex $P$.
The lower bound is motivated by a classical result of Schwarz \cite{schwarz1961genus}. In the subsequent section, we apply these bounds to derive corresponding estimates for several related invariants.

\begin{proposition}\label{prop:bounds_sctmB}
Let $f\colon X\to Y$ be a fibrewise map. Then the following statements hold:
\begin{enumerate}
\item If there exists cohomology classes $v_0, v_1,\ldots, v_k\in H^*(Y;R)$, where $R$ is an arbitrary coefficient ring, such that 
$$
    f^*(v_j) = 0 
        \quad \text{for } j = 0,\ldots, k;
        \quad \text{and} \quad
        v_0\smile v_1\smile \cdots \smile v_k\neq 0\in H^*(Y; R),
$$
then 
$
    \sctmB(f)\geq k+1 
        \text{ for all } m \geq \max\{\deg(v_j): j = 0,\ldots,k\}.
$

\item If $X$ and $Y$ are fibrant spaces, then $\sctmB(f) \leq \catm(Y)$ for $m\geq 1$.
\end{enumerate}
\end{proposition}

\begin{proof}
(1) Let $f\colon X\to Y$ be a factor through a fibration $\rho\colon N_f\to Y$, where $N_f$ denotes the mapping fibre of $f$. 
Thus, there exists a homotopy equivalence $\phi\colon X\to N_f$ such $f = \rho\circ \phi$; see Diagram \eqref{eq:fibration replacement}. 
Since $\phi$ is a homotopy equivalence, it follows that $\sctm(f) = \sctm(\rho)$. 
Moreover, $\phi^*$ is an isomorphism in cohomology. 
Consequently, 
$$
    \ker[f^*\colon H^*(Y;R)\to H^*(X;R)] 
        = \ker[\rho^*\colon H^*(Y;R)\to H^*(N_f;R)].
$$ 
Therefore, applying \cite[Proposition 2.7]{Arora_Datta_Daundkar_Dutta} to fibration $\rho$, together with Propositions \ref{prop:bound_sctmB} and \ref{prop:monotonicity_parametrized sctmB}, we obtain $$\sctmB(f)\geq  \sctm(f) = \sctm(\rho)\geq k+1 ~\text{ for all } m \geq \max\{\deg(v_j): j = 0,\ldots,k\}.$$

(2) By \cite[Corollary 3.7]{Arora_Datta_Daundkar_Dutta} and Theorem \ref{thm:relation_sctmB_sctm}, we obtain $$\sctmB(f) = \sctm(f) = \sctm(\rho)\leq \catm(Y) \quad \text{ for } m\geq 1.$$
This completes the proof.
\end{proof}

\begin{example}
For $n\geq 1$, consider the complex Hopf projection $f\colon S^{4n+3}\to \mathbb{C}P^{2n+1}$, defined as $f(z_0, z_1, \dots, z_{2n+1}) = [z_0 : z_1 : \dots : z_{2n+1}]$. Suppose $X = S^{4n+3},~Y = \mathbb{C}P^{2n+1}$ and $B = \mathbb{H}P^n$. Again, $p_X: S^{4n+3} \to \mathbb{H}P^n$ by $p_X(q_0, q_1, \dots, q_n) = [q_0 : q_1 : \dots : q_n]$ is the quaternionic Hopf map. Note that an element $q\in \mathbb{H}$ is expressed as $q = z+jw$, where $z,w\in \mathbb{C}$. The identification map $p_Y\colon \mathbb{C}P^{2n+1}\to \mathbb{H}P^n$ by $p_Y([z_0 : w_0 : \dots : z_n : w_n]) = [z_0 + jw_0 : \dots : z_n + jw_n]$ is a Hurewicz fibration, and $p_Y\circ f = p_X$. By Proposition \ref{prop:bounds_sctmB}(2), \cite[Proposition 3.2]{Arora_Datta_Daundkar_Dutta} and \cite{CLOT2003}, we have the following relation $$\sctmB(f)\leq \catm(Y)\leq \ct(Y) = 2n+1 \text{ for } m\geq 1.$$ Since $Y$ is simply connected, then $\ct_1(Y) = 0$. Further, $f^*\colon H^*(Y; \mathbb{Z})\to H^*(X; \mathbb{Z})$, where $H^*(X;\mathbb{Z})\cong \mathbb{Z}[\alpha]/(\alpha^2)$ and $H^*(Y;\mathbb{Z})\cong \mathbb{Z}[\beta]/(\beta^{2n+2})$ with $\deg(\alpha) = 4n+3$ and $\deg(\beta) = 2$. Thus, $\beta\in \ker(f^*)$ and $\beta^{2n+1}\neq 0$. It follows that $\sctmB(f)\geq 2n+1$ for $m\geq 2$ by Proposition \ref{prop:bounds_sctmB}(1). Consequently,
$$\sctmB(f) = 
\begin{cases}
    0 & \text{ for } m=1,\\
    2n+1 & \text{ for } m\geq 2.
\end{cases}
$$
\end{example}

\section{Parametrized $m$-category}
\label{sec:parametrized $m$-category}

James and Morris \cite{James_LS_Category} introduced the parametrized Lusternik–Schnirelmann category $\ct_B(X)$ of a fibrewise space $X$ over $B$.
Subsequently, for a fibrewise pointed space $X$ over $B$, Iwase and Sakai \cite{Iwase_Sakai_2010} introduced the parametrized unpointed Lusternik--Schnirelmann category $\ctB(X)$. 
In this section, we introduce the $m$-dimensional analogue of $\ctB(X)$.

\begin{definition}\label{defctB}
Let $X$ be a fibrewise pointed space over $B$. 
The \emph{parametrized unpointed  $m$-dimensional category}, denoted by $\ctmB(X)$, is defined as the smallest integer $k$ for which $X$ has an open cover $\{U_0, \ldots, U_k\}$ such that each $U_i$ has the following property: 
for any fibrewise map $q \colon Q\to U_i$ from a fibrewise CW-complex $Q$ of dimension $m$, we have 
$$\iota_i\circ q \simeq_B s_X\circ \left.p_X\right|_{U_i} \circ q,$$
where $\iota_i \colon U_i \hookrightarrow X$ is the inclusion map. See the following fibrewise homotopy commutative diagram:
\[
\begin{tikzcd}
Q \arrow[r, "q"] & U_i \arrow[r, "\iota_i", hook] \arrow[rd, "p_X|_{U_i}"'] & X \arrow[d, "p_X"]                 \\
                 &                                                          & B \arrow[u, "s_X"', bend right=60]
\end{tikzcd}
\]
If no such integer $k$ exists, then we set $\ctmB(X) = \infty$. We refer to $\ctmB(X)$ simply as the parametrized $m$-category of $X$.
\end{definition}

\begin{proposition}
\label{prop:ctmB_section of s_X}
Let $X$ be a fibrewise pointed space over $B$. Then $\sctmB(s_X) = \ctmB(X).$
\end{proposition}

\begin{proof}
From the above Definitions \ref{def:sctmB} and \ref{defctB}, it follows that $\sctmB(s_X)\leq \ctmB(X)$. Conversely, let $U$ be an open subset of $X$ related to $\sctmB(s_X)$. Suppose $q\colon Q\to U$ is a fibrewise map from a fibrewise CW-complex $Q$ of dimension $m$. Then there exists a section $s\colon Q\to B$ such that $s_X\circ s\simeq_B \iota\circ q$, where $\iota\colon U\to X$ is an inclusion map. Thus, $s\simeq_B p_X\circ \iota\circ q$, since $p_X\circ s_X=\id_B$. This implies that $\iota\circ q\simeq_B s_X\circ s\simeq_B s_X\circ p_X|_U\circ q$, where $p_X|_U = p_X\circ i\colon U\to B$. Hence, $U$ is also related to $\ctmB(X)$. Consequently, $\ctmB(X)\leq \sctmB(s_X)$. This completes the proof.
\end{proof}

We now give some immediate corollaries of Proposition \ref{prop:ctmB_section of s_X}.
\begin{corollary}\label{cor:monotonicity of catmB}
Let $X$ be a fibrewise pointed space. 
\begin{enumerate}
\item If $m\geq n$, then $\ctnB(X)\leq \ctmB(X)\leq \ctB(X)$.
\item If $Y$ is fibrewise pointed homotopy equivalent to $X$, then $\ctmB(X) = \ctmB(Y)$.
\end{enumerate}
\end{corollary}

\begin{proof}
(1) Applying Propositions \ref{prop:bound_sctmB} and \ref{prop:monotonicity_parametrized sctmB} to the map $f = s_X$, we get the desired inequality.

(2) Suppose $\phi \colon X \to Y$ is a fibrewise pointed homotopy equivalence.
Then $\phi$ satisfies $\phi\circ s_X = s_Y$.
Since $\phi$ and $\id_B$ are fibrewise homotopy equivalences satisfying $\phi\circ s_X = s_Y \circ \id_B$, it follows from Proposition \ref{prop:homotopy invariance_sctmB} that
$$
    \sctmB(s_X)
        = \sctmB(s_Y).
$$
Thus, the desired equality follows from Proposition \ref{prop:ctmB_section of s_X}.
\end{proof}

\begin{corollary}\label{cor:relation ctmBX_catmX_b}
Suppose $X$ is a fibrewise pointed space over $B$. Let $X_b$ be a fibre of $X$ at a point $b\in B$, i.e. $X_b = (p_X)^{-1}(b)$. Then ${\mcat(X_b)}\leq \ctmB(X)$ for $m\geq 1$.  
\end{corollary}

\begin{proof}
By Proposition \ref{prop:sctmB of map with fibre}, we have $\mcat(X_b) = \sctm(s_{X_b})\leq \sctmB(s_X) = \ctmB(X)$. 
\end{proof}

\begin{proposition}\label{prop: inequality_sctmB_ctmB}
Let $f\colon X\to Y$ be a fibrewise pointed map. Then $$\sctmB(f)\leq \ctmB(Y).$$
\end{proposition}

\begin{proof}
Let $V$ be an open set in $Y$ associated with $\ctmB(Y)$. Then for any map $q\colon Q\to V$ from a fibrewise CW-complex $Q$ of dimension $m$, we have $\iota\circ q\simeq_B s_Y\circ p_Y|_V\circ q$. This implies $\iota\circ q\simeq_B f\circ s_X\circ p_Y|_V\circ q$, since $f$ is a fibrewise pointed map. Thus, we obtain a map $s = s_X\circ p_Y|_V\circ q\colon Q\to X$ such that $\iota\circ q\simeq_B f\circ s$. Hence $V$ is an open set in $Y$, related to $\sctmB(f)$.
\end{proof}

\begin{remark}
\label{rmk:sctmb_ctmB}
If $f\colon X\to Y$ is a fibrewise fibration with $Y$ being a fibrewise pointed space, then we do not need $f$ to be a pointed map in Propsition \ref{prop: inequality_sctmB_ctmB}. Indeed, consider a homotopy $H\colon I_B(Q)\to Y$ such that $H_0 = \iota\circ q$ and $H_1 =s_Y\circ p_Y|_V\circ q$. Since $f$ is a fibrewise fibration, there exists a map $\widetilde{H}\colon I_B(Q)\to X$ such that $f\circ \widetilde{H}_t = H_t\colon Q\to B$. Define a fibrewise map $s\colon Q\to X$ by $s:= \widetilde{H}_0$. Thus $f\circ s = f\circ \widetilde{H}_0 = H_0 = \iota\circ q.$  
\end{remark}

\begin{proposition}
\label{equality_sctmB_ctmB}
Let $f\colon X\to Y$ be a fibrewise pointed map. If $X$ is fibrewise contractible, then $$\sctmB(f) = \ctmB(Y).$$
\end{proposition}

\begin{proof}
Let $V$ be an open set in $Y$ related to $\sctmB(f)$. 
Then for any map $q\colon Q\to V$, there exists a map $s\colon Q\to X$ such that $f\circ s\simeq_B \iota\circ q$, where $\iota\colon V\to Y$ is the inclusion map. 
Note that $\id_X \simeq_B s_X\circ p_X$, since $X$ is a fibrewise contractible space. 
In addition $p_X\circ s = p_Y|_{V}\circ q$ as $s\colon Q\to X$ is a fibrewise map. 
It follows that $f\circ \id_X\circ s\simeq_B f\circ s_X\circ p_X\circ s\simeq_B s_Y\circ p_Y|_{V}\circ q$. 
Thus $\iota\circ q\simeq_B f\circ s\simeq_B f\circ \id_X\circ s\simeq_B s_Y\circ p_Y|_{V}\circ q.$ Therefore, $V$ is an open set in $Y$ associated with $\ctmB(Y)$ and hence so $\ctmB(Y)\leq \sctmB(f)$. 
Other side inequality follows from Proposition \ref{prop: inequality_sctmB_ctmB}.
\end{proof}

\begin{definition}
Let $Y$ be a fibrewise pointed space and $f\colon X\to Y$ be a fibrewise map. The \emph{parametrized unpointed $m$-dimensional category of $f$}, denoted by $\ctmB(f)$, is the smallest integer $k$ for which $X$ has an open cover $\{U_0, \ldots, U_k\}$ such that for each map $q\colon Q\to U_i$ from a fibrewise CW-complex $Q$ of dimension $m$, we have $$f\circ \iota_i \circ q \simeq_B s_Y\circ p_X|_{U_i}\circ q ~~\text{ for } i=0,\ldots,k,$$
where $\iota_i \colon U_i \hookrightarrow X$ is the inclusion map. See the following fibrewise homotopy commutative diagram:
\[
\begin{tikzcd}
Q \arrow[r, "q"] & U_i \arrow[r, "\iota_i", hook] \arrow[rd, "p_X|_{U_i}"'] & X \arrow[d, "p_X"'] \arrow[r, "f"] & Y \\
                 &                                                          & B. \arrow[ru, "s_Y"']              &  
\end{tikzcd}
\]
\end{definition}

For a fibrewise pointed space $X$ over $B$, observe that $\ctmB(X) = \ctmB(\id_X)$.

\begin{proposition}
\label{rel_among_ctmB}
Let $f\colon X\to Y$ be a fibrewise pointed map. Then $$\ctmB(f)\leq \min \{\ctmB(X),\ctmB(Y)\}.$$
\end{proposition}

\begin{proof}
Let $U$ be an open subset of $X$ associated with $\ctmB(X)$. Then for any map $q\colon Q\to U$ from a fibrewise CW-complex $Q$ of dimension $m$, we have $\iota\circ q\simeq_B s_X\circ p_X|_U\circ q$, where $\iota\colon U\to X$ is the inclusion map. It follows that $f\circ \iota\circ q\simeq_B f\circ s_X\circ p_X|_U\circ q = s_Y\circ p_X|_U\circ q$, since $f$ is a fibrewise pointed map. Therefore, $U$ is associated with $\ctmB(f)$ and so $\ctmB(f)\leq \ctmB(X)$.

Further, assume that $V$ is an open subset of $Y$ related to $\ctmB(Y)$. Let $q\colon Q\to f^{-1}(V)$ be a map from a fibrewise CW-complex $Q$ of dimension $m$. Since $V$ is related to $\ctmB(Y)$, then the map $f\circ \iota_{f^{-1}(V)}\circ q\colon Q\to V$ satisfies the condition $\iota_V\circ (f\circ \iota_{f^{-1}(V)}\circ q)\simeq_B s_Y\circ p_Y|_V\circ (f\circ \iota_{f^{-1}(V)}\circ q)$. Note that $\iota_{f^{-1}(V)}\colon f^{-1}(V)\to X$ and $\iota_V\colon V\to Y$ are inclusion maps. See the following fibrewise homotopy commutative diagram: 
\[
\begin{tikzcd}
Q \arrow[rr, "q"] &  & f^{-1}(V) \arrow[rr, "\iota_{f^{-1}(V)}", hook] \arrow[rrd, "p_X|_{f^{-1}(V)}"'] &  & X \arrow[d, "p_X"'] \arrow[rr, "f"]    &  & V \arrow[lld, "p_Y|_V"] \arrow[rr, "\iota_V", hook] &  & Y \\
                  &  &                                                                                  &  & B \arrow[rrrru, "s_Y"', bend right=15] &  &                                                     &  &  
\end{tikzcd}
\]
Therefore, $f\circ \iota_{f^{-1}(V)}\circ q = \iota_V\circ (f\circ \iota_{f^{-1}(V)}\circ q)\simeq_B s_Y\circ (p_Y|_V\circ f\circ \iota_{f^{-1}(V)})\circ q = s_Y\circ p_X|_{f^{-1}(V)}\circ q$. It follows that $f^{-1}(V)$ is an open subset of $X$ associated with $\ctmB(f)$ and so $\ctmB(f)\leq \ctmB(Y)$. This completes the proof.
\end{proof}

Combining Propositions \ref{prop: inequality_sctmB_ctmB} and \ref{rel_among_ctmB}, we obtain the following corollary.
\begin{corollary}
Suppose $f\colon X\to Y$ is a fibrewise pointed map. Then  $$
    \ctmB(Y)\geq \max\{\sctmB(f),\ctmB(f)\}.
$$
\end{corollary}

The following proposition follows immediately by applying Propositions \ref{prop:product inequality_sctmB} and \ref{prop:ctmB_section of s_X}.

\begin{proposition}
\label{prop:product inequality_ctmB}
Let $X,Y$ be fibrewise pointed spaces. 
If $X,Y$ are normal, then 
$$
    \ctmB(X\times_B Y)\leq \ctmB(X)+\ctmB(Y).
$$
\end{proposition}

\subsection{Bounds on Parametrized $m$-Category}
\hfill\\ \vspace{-0.7em}

\begin{proposition}\label{prop:bounds_ctmB}
Let $X$ be a fibrewise pointed space. The following results hold:
\begin{enumerate}
\item If there exists cohomology classes $u_0,\dots,u_k \in H^*(X;R)$, where $R$ is an arbitrary coefficient ring, such that 
$$
    s_X^*(u_j) = 0 
        \quad \text{for }j=0,\ldots,k;
        \quad \text{and} \quad
        u_0\smile u_1\smile \cdots \smile u_k\neq 0,
$$
then $\ctmB(X)\geq k+1$ for all $m\geq \max\{\deg(u_j): j = 0,\ldots, k\}$.

\item If $X_b$ is the fibre of a fibrant space $X$, then $\catm(X_b)\leq \ctmB(X)\leq \catm(X)$ for $m\geq 1$.
\end{enumerate}
\end{proposition}

\begin{proof}
(1) By Propositions \ref{prop:bounds_sctmB}(1) and \ref{prop:ctmB_section of s_X}, we get the desired result.

(2) It is obvious that $B$ is a fibrant space. Therefore, applying Propositions \ref{prop:bounds_sctmB}(2) and \ref{prop:ctmB_section of s_X}, together with Corollary \ref{cor:relation ctmBX_catmX_b}, we obtain the desired inequalities
\end{proof}

\begin{example}\label{ex:ctmB of trivial bundle}
Let $\zeta:E\to B$ be a real vector bundle of rank $n$, and let $\epsilon$ denote the trivial real line bundle over $B$. Then the Whitney sum $\zeta\oplus\epsilon$ is a real vector bundle of rank $n+1$. The associated unit sphere bundle $S(\zeta\oplus \epsilon)\to B$ has fibre $S^n$. Moreover, the map $s_X\colon B\to S(\zeta \oplus \epsilon)$, defined by $b\mapsto (0_b,1)$ provides a section of this sphere bundle. Consequently, $X = S(\zeta\oplus \epsilon)$ is a fibrewise pointed space over $B$. By Proposition \ref{prop:bounds_ctmB}(2), we have $\catm(S^n)\leq \ctmB(X)\leq \catm(X)$ for $m\geq 1$.

Moreover, if $\zeta$ is a trivial real vector bundle over $S^r$ of rank $n$, then the associated unit sphere bundle $S(\zeta\oplus \epsilon)\to S^r$ has fibre $S^n$. Here $X = S(\zeta\oplus \epsilon) = S^r\times S^n$, since the Whitney sum $\zeta\oplus \epsilon\colon S^r\times \mathbb{R}^{n+1}\to S^r$ is a real vector bundle of rank $n+1$. Therefore, the section $s_X\colon S^r\to S^r\times S^n$, defined as $b\mapsto (b,b_0)$, where $b_0\in S^n$ is a fixed element.
By Proposition \ref{prop:bounds_ctmB}(2) together with \cite[Proposition 3.12]{Arora_Datta_Daundkar_Dutta}, we have $$\catm(S^n)\leq \ctmB(X)\leq \catm(S^r\times S^n)\leq \catm(S^r) + \catm(S^n) \text{ for } m\geq 1.$$ Without loss of generality, assume that $r\geq n$. By \cite[Example 3.21]{Arora_Datta_Daundkar_Dutta}, we obtain $\ctmB(X) = 0$ for $m<n$. 
On the other hand, choose a point $x_0\in S^n$ such that neither $b_0\neq x_0$ and $b_0\neq -x_0$. Let $U_0 = S^r\times S^n\setminus \{x_0\}$ and $U_1 = S^r\times S^n\setminus \{-x_0\}$. Then $X = U_0\cup U_1$. Since $S^n\setminus \{x_0\}$ is contractible, there exists a homotopy $F\colon \big(S^n\setminus \{x_0\}\big)\times I\to S^n$ such that $F(x,0) = x$ and $F(x,1) = b_0$ for all $x\in S^n\setminus \{x_0\}$. Next, define a homotopy $H\colon U_0\times I\to X$ by $H(b,x,t) := (b, F(x,t))$. Thus, $p_X\circ H(b,x,t) = b = p_X|_{U_0}(b,x)$ and $H(b,x,0) = (b,x),\quad H(b,x,1) = (b,b_0) = s_X\circ p_X|_{U_0}(b,x)$. It follows that $s_X\circ p_X|_{U_0}\simeq_B \iota_0$, where $\iota_0\colon U_0\to X$ is the inclusion map. Similarly, we have $s_X\circ p_X|_{U_1}\simeq_B \iota_1$. Hence, $\ctB(X)\leq 1$. By Corollary \ref{cor:monotonicity of catmB}(1), we obtain $1\leq \ctmB(X)\leq \ctB(X)\leq 1$ for $m\geq n$.
Consequently, 
$$\ctmB(X) = 
\begin{cases}
   0 &\text{ for } m<n,\\
   1 &\text{ for }  m\geq n.
\end{cases}
$$
\end{example}

\begin{example}
Every Hirzebruch surface $\Sigma_k$ can be realized as the unit sphere bundle $S(\zeta_k\oplus \epsilon)$ over $S^2$ of a real vector bundle of rank $3$, where $\zeta_k$ is a complex line bundle over $S^2$, regarded as a real vector bundle of rank $2$. By Proposition \ref{prop:bounds_ctmB}(2), we have $\catm(S^2)\leq \ctmB(\Sigma_k)\leq \catm(\Sigma_k)$ for $m\geq 1$. Since $\Sigma_k$ is simply connected, it follows that, for $m=1, ~\ctmB(\Sigma_k)\leq \catm(\Sigma_k) = 0$ by \cite[Lemma 2.1]{MR2879375}. Moreover, the integral cohomology ring of $\Sigma_k$ is given by (see \cite{Cox_Little_Schenck}) $$H^*(\Sigma_k; \mathbb{Z})\cong \mathbb{Z}[\alpha,\beta]/(\alpha^2, \beta^2-k\alpha\beta), \quad \text{ where } \deg(\alpha) = \deg(\beta) =2.$$ 
Here, $p_X\colon X = \Sigma_k\to S^2$ is the projection with a section $s_X\colon S^2\to \Sigma_k$ by $s_X(b) = (0_b,1)$. Moreover, $\alpha = p_X^*(u)$, is the pullback of the generator $u\in H^2(S^2;\mathbb{Z})$ and $\beta$ can be chosen as the Poincaré dual of $[s_X(S^2)]$.
Observe that $\beta - k\alpha\in \ker(s^*_X)$, since $s^*_X(\beta) = ku$ and $s^*_X(\alpha) = u$. Now, $(\beta - k\alpha)^2 = -k\alpha\beta\neq 0$ whenever $k\neq 0$, since $\alpha\beta$ is the generator of $H^4(\Sigma_k; \mathbb{Z})$. Consequently, for $k\neq 0$, Proposition \ref{prop:bounds_ctmB}(1) implies that $\ctmB(\Sigma_k)\geq 2$ for all $m\geq 2$. 
To establish a corresponding upper bound, applying \cite[Proposition 3.2]{Arora_Datta_Daundkar_Dutta} and \cite{Grossman}, we obtain $\catm(\Sigma_k)\leq \ct(\Sigma_k) \leq \frac{\hdim(\Sigma_k)}{\conn(\Sigma_k)+1} = 2.$ 

On the other hand, $\Sigma_0\cong S^2\times S^2$. By Example \ref{ex:ctmB of trivial bundle}, we have $\ctmB(\Sigma_0) = 1$ for $m\geq 2$. Consequently, 
$$\ctmB(\Sigma_k) = 
\begin{cases}
  0 &\text{ for } m =1,\\
  1 &\text{ for } k =0 \text{ and } m\geq 2,\\
  2 &\text{ for } k\neq 0 \text { and } m\geq 2.
\end{cases}
$$
\end{example}


\section{Parametrized $m$-topological complexity}
\label{sec:parametrized $m$-topological complexity}

The notion of parametrized topological complexity was introduced by Cohen, Farber, and Weinberger for fibrant spaces in \cite{C-F-W}. 
Subsequently, this invariant was extended to the setting of arbitrary fibrewise spaces and further studied in \cite{MR4689411}. 
Let $X$ be a fibrewise space over a base space $B$. Consider the fibrewise path fibration $\Pi_X\colon P_B(X)\to \XBX$ defined as 
$$
    (b,\gamma)\mapsto (\gamma(0), \gamma(1)) ~\text{ for } (b,\gamma)\in P_B(X) = B\times_{B^I} X^I.
$$ 
Motivated by the fibrewise formulation of parametrized topological complexity given in \cite[Definition 8]{MR4689411}, we introduce the notion of parametrized $m$-dimensional topological complexity.

\begin{definition}
\label{def:parametrized m-tc}
The \emph{parametrized $m$-dimensional topological complexity} of a fibrewise space $X$, denoted by $\TCmB(X)$, is defined as 
$$
    \TCmB(X) :=\sctmB\big(\Pi_X\colon P_B(X)\to \XBX\big).
$$
This is simply referring to the parametrized $m$-topological complexity of $X$.
\end{definition}

\begin{remark}\label{rmk: rel sctmB and sct}
If $X$ is a fibrant space, then $P_B(X)$ and $\XBX$ are both fibrant spaces. In addition, the fibrewise fibration $\Pi_X\colon P_B(X)\to X\times_B X$ becomes a Hurewicz fibration.  
Consequently, by Theorem \ref{thm:relation_sctmB_sctm}, we have 
$$
    \TCmB(X) 
        = \sctmB\big(\Pi_X\colon P_B(X)\to \XBX\big) = \sctm\big(\Pi_X\colon P_B(X)\to \XBX\big).
$$
Hence, for a fibrant space $X, \TCmB(X)$ may be regarded as an $m$-analogue of the parametrized topological complexity defined in \cite[Definition 4.1]{C-F-W}.
\end{remark}

We first establish fibrewise homotopy invariance of $\TCmB$.

\begin{proposition}
If $X$ and $Y$ are fibrewise homotopy equivalent, then $\TCmB(X) = \TCmB(Y)$.
\end{proposition}

\begin{proof}
If $f \colon X \to Y$ is fibrewise homotopy equivalence, then it induces the following commutative diagram
\[
\begin{tikzcd}
P_{B}(X) \arrow[r] \arrow[d, "\Pi_{X}"'] & P_B(Y) \arrow[d, "\Pi_Y"] \\
\XBX \arrow[r]                           & {Y \times_B Y\,,}        
\end{tikzcd}
\]
where the horizontal arrows are fibrewise homotopy equivalences, see \cite[Proposition 11]{MR4689411} and \cite[Proposition 2.6]{GrantPTC}.
Hence, the result follows from Proposition \ref{prop:homotopy invariance_sctmB}.
\end{proof}

The following result follows from Propositions \ref{prop:bound_sctmB} and \ref{prop:monotonicity_parametrized sctmB}.

\begin{proposition}
\label{prop:monotonicity_TCmB}
Let $m,n$ be positive integers. 
If $n \leq m$, then 
$$
    \TCnB(X)\leq \TCmB(X)\leq \TCB(X).
$$ 
\end{proposition}

\begin{proposition}
\label{prop: equal mtc_parametrized mtc}
Suppose $X$ is a fibrant space, where $X\times_B X$ has the homotopy type of a CW-complex. 
If there exists $n$ such that $\pi_m(X_b) = 0$ for all $m\geq n$, then 
$$
    \TCmB(X) = \TCB(X) \quad \text{ for all $m\geq n-1$. }
$$ 
In particular, if the fibre $X_b$ is aspherical, then $\TCmB(X) = \TCB(X)$ for all $m$.
\end{proposition}

\begin{proof}
By Remark \ref{rmk: rel sctmB and sct}, we have $\TCmB(X) = \sctm(\Pi_X)$ for $m\geq 1$. 
Moreover, applying \cite[Theorem 2.10]{GC} and \cite[Proposition 17 and Lemma 3]{schwarz1961genus} to the fibration $\Omega X_b\hookrightarrow P_B(X)\xrightarrow{\Pi_X} X\times_B X$, we obtain 
$$
    \TC^{n-1}_B(X) = \sct_{n-1}(\Pi_X) = \sct(\Pi_X) = \sctB(\Pi_X) = \TCB(X),
$$
since $\pi_m(\Omega X_b) = \pi_{m+1}(X_b) = 0$ for $m\geq (n-1)$. 
Moreover, from Proposition \ref{prop:monotonicity_TCmB}, it follows that $\TCB(X) = \TC^{n-1}_B(X)\leq \TCmB(X)\leq \TCB(X)$ for all $m\geq n-1$, which completes the proof.
\end{proof}

\begin{example}\label{exam:principal S^1-bundle}
Let $p_X\colon X\to B$ be a principal $S^1$-bundle, where $B$ has homotopy type of a CW-complex. 
Then the fibre product $X\times_B X$ is homeomorphic to $X\times S^1$ and $\TCB(X) = \TC(S^1) = 1$; see \cite[Proposition 4.3]{C-F-W}. 
In particular, $X\times_B X$ has the homotopy type of a CW-complex. 
Hence, by Proposition \ref{prop: equal mtc_parametrized mtc}, we obtain $\TCmB(X) = \TCB(X) = 1$ for all $m\geq 1$.
\end{example}

\begin{example}\label{ex:complex line bundle}
Let $\zeta\colon E\to B$ be a complex line bundle over a CW-complex $B$ equipped with a Hermitian metric. The associated unit sphere bundle $S(\zeta)\to B$ is a principal $S^1$-bundle.
Conversely, every principal $S^1$-bundle $\eta\colon P\to B$ determines a complex line bundle $\bar{\eta}\colon P\times_{S^1} \mathbb{C}\to B$, whose associated unit sphere bundle $S(\bar{\eta})\cong P$ as principal $S^1$-bundle. Consequently, $\TCmB(S(\zeta)) = 1$ for $m\geq 1$ by Example \ref{exam:principal S^1-bundle}.

As a particular instance, consider the lens space $L(k,1)$, for $k\geq 1$, which admits a principal $S^1$-bundle $S^1\hookrightarrow L(k,1)\xrightarrow{\pi} \mathbb{C}P^1\cong S^2$, where the map $\pi$ is induced by the Hopf fibration. In fact, this bundle can be realized as the associated unit sphere bundle of the complex line bundle $\zeta\colon O(k)\to \mathbb{C}P^1$. The associated unit circle bundle $S(\zeta)\cong S^3/{\mathbb{Z}_k} = L(k,1)$, where the cyclic group $\mathbb{Z}_k = \{\zeta : \zeta^k = 1\}\subset S^1$ acts freely on $S^3\subset \mathbb{C}^2$ by scalar multiplication, given by $\zeta (z_1, z_2) := (\zeta z_1, \zeta z_2)$. The corresponding orbit space is the lens space $L(k,1)$. Thus, taking $X = L(k,1)$ and $B = S^2$, we obtain $\TCmB(X) = 1$ for all $m\geq 1$.

In addition, let $\zeta$ denote the tautological complex line bundle over $\mathbb{C}P^n$.  Then the associated unit sphere bundle $S(\zeta)\to \mathbb{C}P^n$ is a principal $S^1$-bundle, with total space $S(\zeta)\cong S^{2n+1}$. Farber and Weinberger \cite[Example 10]{Farber_Weinberger} showed that $\TCB(S(\zeta)) = 1$.  Moreover, for $m\geq 1$, we have $\TCmB(S(\zeta)) = 1$.
\end{example}

\begin{proposition}
\label{prop:TCmB_product space}
Let $X,Y$ be fibrewise spaces over $B$ such that $X,Y$ are metrizable and $B$ is Hausdorff. Then 
$$
    \TCmB(X\times_B Y)\leq \TCmB(X)+\TCmB(Y).
$$   
\end{proposition}

\begin{proof}
By the given assumptions, both $X\times_B X$ and $Y\times_B Y$ are normal spaces. 
Therefore, applying Proposition \ref{prop:product inequality_sctmB} to the maps $\Pi_X\colon P_B(X)\to X\times_B X$ and $\Pi_Y\colon P_B(Y)\to Y\times_B Y$, we obtain the desired result.
\end{proof}

\begin{proposition}
\label{prop: inequality_TCmB_TCmB'}
Let $X$ be a fibrewise space over $B$. 
Suppose that $B'\subset B$ and $X' = (p_X)^{-1}(B')$. 
Then 
$$
    \TCmL(X')\leq \TCmB(X).
$$
In particular, if $X_b$ is a fibre at a point $b \in B$, then $\TCm(X_b)\leq \TCmB(X)$.
\end{proposition}

\begin{proof}
Consider the fibrewise fibrations $\Pi_X\colon P_B(X)\to \XBX$ and $\Pi_{X'}\colon P_{B'}(X')\to X'\times_{B'} X'$. 
These fibrations fit into the following pullback diagram:
\[
\begin{tikzcd}
P_{B'}(X') \arrow[r, hook] \arrow[d, "\Pi_{X'}"'] & P_B(X) \arrow[d, "\Pi_X"] \\
X'\times_{B'} X' \arrow[r, hook]                  & {\XBX\,.}                
\end{tikzcd}
\]
Hence, the desired first inequality follows from Lemma \ref{lem:inequality between two bases}. 
In addition, taking $B'=\{b\}$, we obtain $X' = (p_X)^{-1}(B') = X_b$. Consequently, the second inequality follows from the first.
\end{proof}


\begin{corollary}
\label{cor:trival fibration_TCmB}
Let $p_X\colon X\to B$ be a trivial fibration with fibre $X_b$ at a point $b\in B$. 
\begin{enumerate}
\item $\TCm(X_b)\leq \TCmB(X)\leq \TC(X_b)$ for all $m$.

\item If $X_b$ and $B$ have homotopy type of CW-complexes and there exists some $n$ such that $\pi_m(X_b) = 0$ for all $m\geq n$, then $\TCmB(X) = \TC(X_b)$ for all $m\geq n-1$. 
\end{enumerate}
\end{corollary}

\begin{proof}
Since $X\cong X_b\times B$, we have $\TCB(X)=\TC(X_b)$ by \cite[Example 4.2]{C-F-W}. 
Thus, it suffices to establish (1) and (2) with $\TCB(X)$ in place of $\TC(X_b)$.
Then the statement (1) follows from Proposition \ref{prop: inequality_TCmB_TCmB'} and Proposition \ref{prop:monotonicity_TCmB}.
Moreover, since $X\times_B X\cong (X_b\times X_b)\times B$, it follows that $X\times_B X$ has homotopy type of a CW-complex. 
Therefore, the equality in (2) follows from Proposition \ref{prop: equal mtc_parametrized mtc}.
\end{proof}

Recall that a fibrewise space $X$ is said to be \emph{fibrewise $k$-connected} if, for every point $b \in B$, the fibre $X_b = p^{-1}(b)$ is $k$-connected. 
Likewise, $X$ is called \emph{fibrewise weakly contractible} if, for every $b\in B$, the fibre $X_b$ is weakly contractible in the ordinary topological sense. 
A fibrewise map $f\colon X\to Y$ is said to be \emph{fibrewise $k$-connected}, if the induced map $f_b\colon X_b\to Y_b$ between the corresponding fibres is $k$-connected for all $b\in B$. It is usually not the same as $f$ being $k$-connected as a map of total spaces. 
The two notions agree when $X$ and $Y$ are fibrant spaces, because then the long exact sequences of the fibrations compare the fibre maps with the map on total spaces, and a five-lemma argument relates them.

\begin{proposition}
\label{prop: fibre conn_TCmB}
Let $X$ be a fibrewise space over $B$. 
The following results hold:
\begin{enumerate}
\item If $\TCnB(X) = 0$, then $X$ is fibrewise $n$-connected. 


\item For a fibrant space $X$ over a path connected base $B$ with the fibre $X_b$ at a point $b \in B$, we have $\TC^n_B(X) = 0$ if and only if $\TC^n(X_b) = 0$ if and only if $X$ is fibrewise $n$-connected.
\end{enumerate}
\end{proposition}

\begin{proof}

(1) By Proposition \ref{prop:monotonicity_TCmB}, we have $\TCmB(X) = 0$ for all $m\leq n$. 
For any $b\in B$, Proposition \ref{prop: inequality_TCmB_TCmB'} implies that $\TCm(X_b) = 0$ for all $m\leq n$. 
Let $p\colon S^m\to X_b$ be a map. Consider the inclusion map $\iota_1\colon X_b\to X_b\times X_b$, defined by $x\mapsto (x_0,x)$, where $x_0$ is a base point in $X_b$. The composite map $\iota_1\circ p\colon S^m\to X_b\times X_b$ admits a section of the fibration $\pi_2\colon X_b^I\to X_b\times X_b$, since $\TCm(X_b) = 0$; see \cite[Definition 2.1 \& Definition 4.1]{Arora_Datta_Daundkar_Dutta}. Thus, there exists a map $s'\colon S^m\to X^I_b$ such that $\pi_2\circ s' = \iota_1\circ p$. Consider a map $H\colon S^m\times I\to X_b$, defined as $H(x,t) = s'(x)(t)$ for $(x,t)\in S^m\times I$. It follows that $H(x,0) = s'(x)(0) = x_0$ and $H(x,1) = s'(x)(1) = p(x)$. Thus, $p\simeq c_{x_0}$, where $c_{x_0}$ is the constant map at $x_0$. 
Hence, $\pi_m(X_b, x_0) = 0$ for all $m\leq n$; see \cite[Page 346]{hatcher}. 


(2) By (1), it is enough to show that if $X$ is fibrewise $n$-connected, then $\TCnB(X) = 0$.
Suppose that $X$ is fibrewise $n$-connected.
Since $X$ is a fibrant space, by Remark \ref{rmk: rel sctmB and sct}, the fibrewise fibration $\Pi_X\colon P_B(X)\to X\times_B X$ is a Hurewicz fibration, and $\TCmB(X) = \sctm(\Pi_X\colon P_B(X)\to X\times_B X)$. 
Observe that the fibre of the fibration $\Pi_X\colon P_B(X)\to X\times_B X$ is homotopy equivalent to $\Omega X_b$, which is $(n-1)$ connected. 
It suffices to show that $\sctm(\Pi_X) = 0$ for all $m\leq n$. 
Let $q\colon Q\to X\times_B X$ be a map from a CW-complex $Q$. 
Since the fibre $X_b$ is path connected for all $b \in B$, we have a lift of $q$ over the zero skeleton $Q^{(0)}$ of $Q$.
Assume that a lift has been constructed over the $k$-th skeleton $Q^{(k)}$. 
The obstruction to extending this lift over the $(k + 1)$-st skeleton lies in the cohomology group $H^{k+1}\left(Q; \pi_k(\Omega X_b)\right)$. 
Since $\Omega X_b$ is $(n-1)$-connected, the lift extends successively over the $n$-th skeleton of $Q$. 
In particular, if $Q$ has dimension at most $n$, then the lift extends over all of $Q$. 
Thus, there exists a lift $s\colon Q\to P_B(X)$ such that $\Pi_X \circ s = q$.
It follows that $\TCmB(X) = \sctm(\Pi_X\colon P_B(X)\to X\times_B X) = 0$ for all $m\leq n$. 
\end{proof}

\begin{corollary}
\label{cor:TCmB_weakly contractible}
Let $X$ be a fibrewise space over $B$ with the fibre $X_b$ at a point $b \in B$. 
The following results hold:
\begin{enumerate}
\item If $\TCm(X_b) = 0$ for some $m> \conn(X_b)$, then $X_b$ is weakly contractible.

\item For a fibrant space $X$ over a path connected base $B$, we have $\TCmB(X) = 0$ for all $m$ if and only if $\TCm(X_b) = 0$ for all $m$ if and only if $X$ is fibrewise weakly contractible.
\end{enumerate}
\end{corollary}

\begin{proof}
(1) Assume that $\conn(X_b) = k$ and $\TCm(X_b) = 0$ for some $m> k$. 
Applying Proposition \ref{prop:monotonicity_TCmB}, to the singleton base $B=\{b\}$, we have $\TC^n(X_b) = 0$ for all $n \leq k+1$. 
But Proposition \ref{prop: fibre conn_TCmB}(1) implies that the connectivity of $X_b$ is strictly greater than $k$, contradicting the assumption that $\conn(X_b) = k$. 
Hence, $\conn(X_b)$ is not finite, and so it must be weakly contractible.

(2) The result follows from Proposition \ref{prop: fibre conn_TCmB}(2). 
\end{proof}

\subsection{Bounds on parametrized $m$-topological complexity}
\hfill\\ \vspace{-0.7em}

\begin{proposition}
\label{prop:TCmB_ctmB relation}
Let $X$ be a fibrewise pointed space. 
Then the following inequalities hold:
\begin{enumerate}
\item $\ctmB(X) \leq \TCmB(X)\leq \ctmB(X\times_B X)$. 
\item $\TCmB(X) \leq 2\, \ctmB(X)$, provided that $X$ is a normal space.
\end{enumerate}
\end{proposition}

\begin{proof}
(1) Observe that the fibrewise path space fibration $\Pi_X\colon P_B(X)\to X\times_B X$ is a fibrewise pointed map. Hence, applying Proposition \ref{prop: inequality_sctmB_ctmB} to $\Pi_X\colon P_B(X)\to X\times_B X$, we get the inequality $\TCmB(X)\leq \ctmB(X\times_B X)$. 
Further, consider the following pullback diagram:
\begin{equation}
\label{eq:pullback_bd_TC}
\begin{tikzcd}
\iota^*_2(P_B(X)) \arrow[d, "\iota^*_2(\Pi_X)"'] \arrow[r] & P_B(X) \arrow[d, "\Pi_X"] \\
X \arrow[r, "\iota_2"']                                    & {X \times_B X,}          
\end{tikzcd}
\end{equation}
where $\iota_2\colon X\to X\times_B X$, defined as $x\mapsto (s_X\circ p_X(x), x)$. By Lemma \ref{lem:sctmB homotopy pullback}, we have
$$
        \sctmB(\iota^*_2(\Pi_X)) 
        \leq \sctmB(\Pi_X) 
        = \TCmB(X).
$$
It suffices to show that $\ctmB(X)\leq \sctmB(\iota^*_2(\Pi_X))$. Observe that $\iota_2^*(P_B(X)) =\{(x,\gamma)\in X\times P_B(X): \gamma(0)=s_X(p_X(x)),\;\gamma(1)=x\}$ and that the map $\iota^*_2(\Pi_X)$ is given by the projection onto the first coordinate. Suppose $U$ is an open subset of $X$ related to $\sctmB(X)$. Let $q\colon Q\to U$ be a fibrewise map from a fibrewise CW-complex $Q$ of dimension $m$. Since $\iota^*_2(\Pi_X)$ is a fibrewise fibration, there exists a strict section $s\colon Q\to \iota^*_2(P_B(X))$ such that $\iota^*_2(\Pi_X)\circ s = \iota_U\circ q$, where $\iota_U\colon U\to X$ is the inclusion map. By the definition of the pullback, the section $s$ is necessarily of the form $s(a):= (\iota_U\circ q(a),\gamma_a)$ for $a\in Q$, where $\gamma_a$ is a path lying in a fibre of $X$ satisfying $\gamma_a(0)=s_X\circ p_X\circ \iota_U\circ q(a)$ and $\gamma_a(1)=\iota_U\circ q(a)$. Define a homotopy $H\colon I_B(Q)\to X$ by $H(a,t):= \gamma_a(t)$. By construction, $H(a,0) = \gamma_a(0) = s_X\circ p_X|_U\circ q(a)$ and $H(a,1) = \gamma_a(1) = \iota_U\circ q(a)$. Moreover, $p_X\circ H_t(a) = p_X\circ \gamma_a(t) = p_X|_U\circ q(a) = p_Q(a)$. Thus, $H$ is a fibrewise homotopy between $\iota_U\circ q$ and $s_X\circ p_X|_U\circ q$. It follows that $U$ is also related to $\ctmB(X)$. Consequently, $\ctmB(X)\leq \sctmB(\iota^*_2(\Pi_X))$.


(2) If $X$ is a normal space, then we get the desired result by Proposition \ref{prop:product inequality_ctmB}.
\end{proof}

For a fibrewise space $X$, the following proposition determines the bounds of the parametrized $m$-dimensional topological complexity of $X$. 
We denote by $\Delta_X\colon X\to \XBX$ the fibrewise diagonal map, defined by $\Delta_X(x):= (x,x)$.

\begin{proposition}
\label{prop:bounds_TCmB}
Let $X$ be a fibrewise space. 
Then the following statements hold:
\begin{enumerate}
\item If there exist cohomology classes $u_0, \ldots, u_k\in H^*(\XBX; R)$, where $R$ is an arbitrary coefficient ring, such that 
$$
    (\Delta_X)^*(u_i) = 0 \text{ for }i=0,\ldots, k,
    \quad \text{ and } \quad
    u_0\smile \cdots \smile u_k\neq 0,
$$
then $\TCmB(X)\geq k+1$ for all $m\geq \max\{\deg(u_i): i=0,\ldots,k\}$. 

\item If $X$ is a fibrant space, then $\TCmB(X)\leq \catm(X\times_B X)$ for all $m$.
\end{enumerate}
\end{proposition}

\begin{proof}
(1) Recall that the map $\gamma_X\colon X\to P_B(X)$, defined by $x\mapsto (p_X(x), c_x)$, is a fibrewise homotopy equivalence, where $c_x\colon I\to X$ denotes the constant path at $x$ (see Remark \ref{prim}). 
Thus, $(\gamma_X)^*\colon H^*(P_B(X); R)\to H^*(X; R)$ is an isomorphism. 
Moreover, the following diagram commutes: 
\[
\begin{tikzcd}
X \arrow[rd, "\Delta_X"'] \arrow[rr, "\gamma_X"] &                  & P_B(X) \arrow[ld, "\Pi_X"] \\
                                                 & {X\times_B X\,.} &                           
\end{tikzcd}
\]
Therefore, $\ker\left((\Delta_X)^*\right) = \ker\left((\Pi_X)^*\right)$.
It follows that $(\Pi_X)^*(u_i) = 0$ for $i=0,\ldots, k$. By Proposition \ref{prop:bounds_sctmB}(1), we obtain $\TCmB(X) = \sctmB(\Pi_X)\geq k+1$ for $m\geq \max\{\deg(u_i): i=0,\ldots,k\}$.

(2) Applying Proposition \ref{prop:bounds_sctmB}(2) to fibration $\Pi_X\colon P_B(X)\to X\times_B X$, together with Remark \ref{rmk: rel sctmB and sct}, we have $\TCmB(X) = \sctmB(\Pi_X)\leq \catm(X\times_B X)$.
\end{proof}

\begin{remark}
A \emph{zero divisor} here means an element of the kernel of the homomorphism $(\Delta_X)^*\colon H^*(X\times_B X;R)\to H^*(X;R)$. The \emph{zero divisor cup-length}, written $\zclBR(X)$, is the largest integer $k$ such that there are $k$ elements in $\ker(\Delta_X)^*$ whose product (the cup product) is nonzero. 
\end{remark}

\begin{example}\label{ex:TC unit tangent bundle}
Consider an unit tabgent bundle of sphere $S^n$ by $$UTS^n=\{(b,v)\in\mathbb R^{n+1}\times\mathbb R^{n+1} : \|b\|=1,\ \|v\|=1,\ \langle b,v\rangle=0\}.$$
The projection $\tau\colon UTS^n\to S^n$, defined by $(b, v)\mapsto b$, is a fibre bundle. For an odd integer $n$, the map $\tau$ admits a non zero global section $s\colon S^n\to UTS^n$ given by $s(b)=(b,v(b))$, where $v(b_1,\ldots, b_{n+1}) = (-b_2,b_1,-b_4,b_3,\ldots, -b_{n+1},b_n)$. The unit tangent bundle $X = UTS^n$ is a fibrewise pointed space over $B=S^n$ with the fibre $X_b = S^{n-1}$ for any odd integer.
Applying Propositions \ref{prop:monotonicity_TCmB} and \ref{prop:TCmB_ctmB relation}, we have $$\ctmB(X)\leq \TCmB(X)\leq \TCB(X) \text{ for } m\geq 1.$$ 
By Proposition \ref{prop: fibre conn_TCmB}, we have $\TCmB(X) = 0$ for all $m\leq n-2$, since $X$ is a fibrewise $(n-2)$ connected space. Therefore, $\ctmB(X)\leq \TCmB(X) = 0$ for $m\leq n-2$. Moreover, Proposition \ref{prop:bounds_ctmB}(2) together with \cite[Example 3.21]{Arora_Datta_Daundkar_Dutta} implies that $1 = \catm(S^{n-1})\leq \ctmB(X)$ for all $m\geq n-1$.  
For an odd integer $n\geq 3$, we have $\TCB(X) =2$ by \cite[Theorem 1.4]{Minowa_PTC}. It follows that $\ctmB(X)\leq \TCmB(X)\leq 2$.
Consequently, for an odd integer $n\geq 3$, we obtain
$$
\ctmB(X) = 
\begin{cases}
 0 & \text{ for } m<n-1,\\
 1 \text{ or } 2 & \text{ for } m\geq n-1.
\end{cases}
$$
It remains to show that $\TCmB(X)\geq 2$ for $m\geq n-1$.
For an odd $n\geq 3$, we can apply Leray–Hirsch theorem to the fibre bundle $S^{n-1}\to X\xrightarrow{\tau} S^n$.
Let $x\in H^{n-1}(X;\mathbb{Z})$ be a class restricting to the generator of the fibre $H^{n-1}(S^{n-1};\mathbb{Z})$, and let $y = \tau^*(u) \in H^n(X;\mathbb{Z})$ be the pullback of the generator $u \in H^n(S^n;\mathbb{Z})$. Then the set $\{1,x,y,xy\}$ form an additive $\mathbb{Z}$ basis of $H^*(X;\mathbb{Z})$ with $x^2 = y^2 = 0$. Again, apply Leray–Hirsch theorem to the bundle $S^{n-1}\times S^{n-1}\to X\times_B X\xrightarrow{\hat{\tau}} S^n$, defined by $(x,x')\mapsto \tau(x)$. The cohomology classes $x_1,x_2\in H^*(X\times_B X;\mathbb{Z})$ restricting to the two generators of the fibre $H^{n-1}(S^{n-1}\times S^{n-1};\mathbb{Z})$. Here, $x_1 = p^*_1(x), ~x_2 = p^*_2(x)$ and $p_1, p_2 : X \times_B X \to X$ denote the projections onto the first and second factors, respectively. Thus, the set $\{1, x_1, x_2, y, x_1 x_2, x_1 y, x_2 y, x_1 x_2 y\}$ form a $\mathbb{Z}$-basis of $H^*(X\times_B X;\mathbb{Z})$. Let $\Delta_X\colon X\to X\times_B X$ be the diagonal map. It follows that $(\Delta_X)^*(x_1 - x_2) = 0$, since $p_1\circ \Delta_X = p_2\circ \Delta_X$. Now, $(x_1 - x_2)^2 = -2x_1x_2\neq 0$ and $(x_1 - x_2)^3 = 0$. By Proposition \ref{prop:bounds_TCmB}, we obtain $\TCmB(X)\geq 2$ for $m\geq n-1$.
Consequently, for $n\geq 3$, we have
$$
\TCmB(X) = 
\begin{cases}
 0 & \text{ for } m<n-1,\\
 2 & \text{ for } m\geq n-1, \text{ whenever } n \text{ is an odd integer}.
\end{cases}
$$
\end{example}

\begin{example}
Consider a principal $SU(n)$-bundle $X$ over $S^3$. For $n\geq 3$, the bundle is trivial. Therefore, Corollary \ref{cor:trival fibration_TCmB} implies that $\TCm(SU(n))\leq \TCmB(X)\leq \TC(SU(n))$ for $n\geq 3$. By \cite{CLOT2003}, we have $\TC(SU(3)) = \ct(SU(3)) = 2$. 
The integral cohomology ring of $SU(3)$ is given by $H^*(SU(3);\mathbb{Z})\cong \Lambda_{\mathbb{Z}}(\alpha,\beta)$, where $\deg(\alpha) = 3$ and $\deg(\beta) = 5$. 
Observe that the kernel of the map $\smile \colon H^*(SU(3);\mathbb{Z})\otimes_{\mathbb{Z}} H^*(SU(3);\mathbb{Z})\to H^*(SU(3);\mathbb{Z})$ contains the cohomology classes $(\alpha\otimes 1 - 1\otimes \alpha)$ and $(\beta\otimes 1 - 1\otimes\beta)$. Their product is given by 
$$(\alpha\otimes 1 - 1\otimes \alpha)(\beta\otimes 1 - 1\otimes\beta) = \alpha\beta\otimes 1 -\alpha\otimes\beta + \beta\otimes\alpha + 1\otimes \alpha\beta \neq 0.$$ 
By \cite[Proposition 4.6]{Arora_Datta_Daundkar_Dutta}, we obtain $\TCm(SU(3))\geq 2$ for $m\geq 5$.  It follows that $\TCmB(X) = 2$ for $m\geq 5$. Since $SU(3)$ is $2$-connected, then $\TCmB(X) = 0$ for $m\leq 2$ by Proposition \ref{prop: fibre conn_TCmB}. Consequently,
$$
\TCmB(X) = 
\begin{cases}
    0 & \text{ for } m\leq 2,\\
    1 \text { or } 2 & \text{ for } 3\leq m <5,\\
    2 & \text{ for } m\geq 5.
\end{cases}$$
\end{example}

\begin{example}
The \emph{configuration space} of $n$ distinct ordered points lying in $\rr^d$ is given by $F(\rr^d,n) = \{(x_1,\ldots,x_n)\in (\rr^d)^n: x_i\neq x_j \text{ for all } 1\leq i\neq j\leq n\}$.
Consider the \emph{Fadell-Neuwirth fibration} $p_X\colon X\to B$, defined by 
$$(x_1,\ldots,x_{r+n})\mapsto (x_1,\ldots,x_r),$$ where $X=F(\rr^d,r+n)$ and $B=F(\rr^d,r)$. The fibre of $X$ is $F(\rr^d\setminus \{x_1,\ldots, x_r\}, n)$, which is $(d-2)$ connected. By Proposition \ref{prop: fibre conn_TCmB}, we have $\TCmB(X) = 0$ for $m< d-1$. Moreover, using Proposition \ref{prop:monotonicity_TCmB}, together with \cite[Proposition 7.2]{C-F-W}, we obtain $$\TCmB(X)\leq \TCB(X)\leq \frac{2n(d-1)+(r-1)(d-1)+1}{d-1}.$$ Thus, $\TCmB(X)\leq 2n+r-1$. By Proposition \ref{prop:bounds_TCmB}, we have $\TCmB(X)\geq \zclBR(X)$ for $m\geq d-1$. Therefore, the computation of the lower bound of $\TCmB(X)$ is exactly analogous to the computation of the lower bound of  $\TCB(X)$ for $m\geq d-1$. Consequently, by \cite{C-F-W}, we obtain $$\TCmB(X) = 
\begin{cases}
    0 & \text{ if } m < d-1,\\
    2n+r-1 & \text{ if } m\geq d-1 ~\& ~d \text{ odd},\\
    2n+r -2 & \text{ if } m\geq d-1 ~\& ~d \text{ even}.
\end{cases}
$$
\end{example}

The following result establishes the strict inequality in Proposition \ref{prop:monotonicity_TCmB}.
\begin{example}
Consider a trivial fibration $S^3\to S^3\times S^4\xrightarrow{q_2} S^4$ and a twistor fibration $S^2\to \mathbb{C}P^3\xrightarrow{p} S^4$. Let $X = S^3\times S^4, ~Y =\mathbb{C}P^3$ and $B= S^4$. By Proposition \ref{prop: fibre conn_TCmB}, we have $\TCmB(X) = 0$ for $m\leq 2$. Applying Corollary \ref{cor:trival fibration_TCmB} together with Proposition \ref{prop:bounds_TCmB} and \cite[Example]{Farber-TC}, we obtain $1 = \zclR(S^3)\leq \TCm(S^3)\leq \TCmB(X)\leq\TC(S^3) = 1$ for $m\geq 3$. Consequently, $\TCmB(X) = \TCB(X) = \TC(S^3) = 1$ for $m\geq 3$.

Now, Proposition \ref{prop: fibre conn_TCmB} implies that $\TCmB(Y) = 0$ for $m = 1$. Applying Propositions \ref{prop:monotonicity_TCmB}, \ref{prop:bounds_TCmB} along with \cite[Proposition 7.2]{C-F-W}, we obtain $\zclBR(Y)\leq \TCmB(Y)\leq \TCB(Y)\leq 4$ for $m\geq 2$. It suffices to show that $\zclBR(Y)\geq 4$ whenever $R = \mathbb{Z}$. 
First, we use the Leray-Hirsch theorem on twistor fibration $S^2\to Y\xrightarrow{p} B$. Let $\alpha\in H^2(Y;\mathbb{Z})$ be a generator that restricts to the fibre and becomes a generator of $H^2(S^2;\mathbb{Z})$. Moreover, let $u\in H^4(B;\mathbb{Z})$ be a genearator. By Leray-Hirsch theorem $p^*(u) = \alpha^2$, since $\alpha p^*(u)$ becomes a generator of $H^6(Y;\mathbb{Z})$. Further, we use Leray-Hirsch theorem to the following fibration induced by above twistor fibration: $$S^2\times S^2\to Y\times_B Y\xrightarrow{p\times_B p} B, \quad \text{defined as } (p\times_B p)(x,y) = p(x).$$ 
Suppose $\alpha_1, \alpha_2\in H^2(Y\times_B Y;\mathbb{Z})$ denote the pullback of a generator $\alpha\in H^2(Y;\mathbb{Z})$ under the two projection maps $p_i\colon Y\times_B Y\to Y$, respectively i.e., $\alpha_i = p^*_i(\alpha)$ for $i=1,2$. Restricted to the fibre, $\alpha_1$ and $\alpha_2$ become the generators of $H^2(S^2\times S^2;\mathbb{Z})$. Moreover, the set $\{1,\alpha_1,\alpha_2,\alpha_1\alpha_2\}$ restricts to an additive basis of $H^*(S^2\times S^2;\mathbb{Z})$.
Therefore, $\alpha^2_1 = \alpha^2_2 = (p\times_B p)^*(u)$ and $\alpha^4_1 = \alpha^4_2 = 0$, since $\alpha^2_i = p^*_i(\alpha^2) = p^*_i(p^*(u)) = (p\circ p_i)^*(u)$ for $i=1,2$. Now, observe that $\alpha_1 - \alpha_2\in \ker[\Delta_Y^*\colon H^*(Y\times_B Y;\mathbb{Z})\to H^*(Y;\mathbb{Z})]$. 
Their product is given by $$(\alpha_1 - \alpha_2)^4 = \alpha^4_1 - 4\alpha^3_1\alpha_2 + 6\alpha^2_1\alpha^2_2 - 4\alpha_1\alpha^3_2 + \alpha^4_2 = -8\alpha^2_1(\alpha_1\alpha_2)\neq 0,$$ since $\alpha^2_1(\alpha_1\alpha_2) = (p\times_B p)^*(u)(\alpha_1\alpha_2)$ is a generator of $H^8(Y\times_B Y;\mathbb{Z})$ by Leray-Hirsch theorem. Hence, $\zclR(Y)\geq 4$ for $R=\mathbb{Z}$. Consequently, $\TCmB(Y) = \TCB(Y) = 4$ for $m\geq 2$.

By Proposition \ref{prop:TCmB_product space}, we have $\TC^2_B(X\times_B Y)\leq \TC^2_B(Y) = 4$. It remains to prove that $\TC^2_B(X\times_B Y) = 4$ and $\TCmB(X\times_B Y) = \TCB(X\times_B Y) = 5$ for $m\geq 3$. By Proposition \ref{prop:monotonicity_TCmB} together with \cite[Example 4.2 \& Corollary 6.2]{C-F-W}, we have $\TCmB(X\times_B Y)\leq \TCB(X\times_B Y) \leq \TCB(X) + \TCB(Y) = 5$. Let $E = X\times_B Y$, and $\bar{p} = q_2\times_B p$. First, observe that $E\cong S^3\times \mathbb{C}P^3$. There exist generators $\beta, \gamma\in H^*(E;\mathbb{Z})$, where $\deg(\beta) = 3,~\deg(\gamma) =2$ and $\beta^2 = \gamma^4 =0$.
Next, applying the Leray-Hirch theorem on fibration $S^3\times S^2\to E\xrightarrow{\bar{p}} B$, defined as $(x,y)\mapsto p(y)$, it follows that the set $\{1,\beta,\gamma, \beta\gamma\}$ restricted to the fibre form an additive basis of $H^*(S^3\times S^2;\mathbb{Z})$. 
Further, we have $(\bar{p})^*(u) = \gamma^2$. Again, applying the Leray-Hirsch theorem to the following fibration: $$(S^3\times S^2)\times (S^3\times S^2)\to E\times_B E\xrightarrow{\bar{p}\times_B \bar{p}} B, \quad \text{by } (e,e') = \bar{p}(e).$$  
Consider the cohomology classes $\beta_i,\gamma_i\in H^*(E\times_B E;\mathbb{Z})$ as the pullback of the classes $\beta$ and $\gamma$, respectively, under two projection maps $\bar{p}_i\colon E\times_B E\to E$, i.e., $\beta_i = \bar{p}^*_i(\beta)$ and $\gamma_i = \bar{p}^*_i(\gamma)$ for $i=1,2$. Similarly to the above, the set $\big\{\beta_i\beta_j\gamma_{i'}\gamma_{j'}: \beta_0 = \gamma_0 =1 \text{ for } i,i'\in \{0,1\},~j,j'\in \{0,2\}\big\}$ restricts to the fiber and forms an additive basis of $H^*\big((S^3\times S^2)\times (S^3\times S^2);\mathbb{Z}\big)$. In addition, $\gamma^2_1 = \gamma^2_2 = (\bar{p}\times_B \bar{p})^*(u), ~\gamma^4_1 = \gamma^4_2 = 0$ and $\beta^2_1 = \beta^2_2 = 0$. Moreover, cohomology classes $\beta_1 - \beta_2, \gamma_1 - \gamma_2\in \ker[\Delta_E^*\colon H^*(E\times_B E;\mathbb{Z})\to H^*(E;\mathbb{Z})]$. Therefore, the products are given by $$(\gamma_1 - \gamma_2)^4 = -8\gamma^2_1(\gamma_1\gamma_2)\neq 0 \text{ and } (\beta_1 - \beta_2)(\gamma_1 - \gamma_2)^4 = 8\gamma^2_1\beta_2(\gamma_1\gamma_2) - 8\gamma^2_1\beta_1(\gamma_1\gamma_2)\neq 0,$$ since $\gamma^2_1\beta_2(\gamma_1\gamma_2)$ and $\gamma^2_1\beta_1(\gamma_1\gamma_2)$ are two different bases in $H^{11}(E\times_B E;\mathbb{Z})$. By Proposition \ref{prop:bounds_TCmB}, we obtain $\TC^2_B(E)\geq 4$ and $\TCmB(E)\geq 5$ for $m\geq 3$. Consequently, $$\TCmB(X\times_B Y) = 
\begin{cases}
  0 &\text{ for } m = 1,\\
  4 &\text{ for } m = 2,\\
  5 &\text{ for } m\geq 3.
\end{cases}
$$
\end{example}

\subsection{Fibrational inequality}
\hfill\\ \vspace{-0.7em}

Let $p\colon E\to B$ be a fibration with fibre $F$ in the category $\mathbf{Top}$. Farber and Grant \cite[Lemma~7]{F-G} established the following inequality:
\begin{equation}\label{eq:TC(E)_TC(F)_Cat}
\TC(E)+1 \leq (\TC(F)+1)(\ct(B\times B)+1),
\end{equation}
which relates the topological complexity of the total space and the fibre to the classical Lusternik–Schnirelmann category of $B\times B$. 

In this subsection, we establish a parametrized $m$-analogue of the corresponding inequality in the category $\mathbf{Top}_B$.
Let $\pi\colon E\to X$ be a fibrewise fibration, where $X$ is a fibrewise pointed space.
Suppose that $F$ is the fibre of $\pi\colon E\to X$ at $s_X(B)$; that is, $F = \pi^{-1}(s_X(B))$. 
Then $F$ fits into the following pullback diagram: 
\[
\begin{tikzcd}
F \arrow[d, "p_X \circ \pi|_F"'] \arrow[r, "\iota", hook] & E \arrow[d, "\pi"] \\
B \arrow[r, "s_X"']                                       & X.                
\end{tikzcd}
\]
Thus, $F$, $E$, and $X$ are all fibrewise spaces over $B$ and the following diagram commutes:
\[
\begin{tikzcd}[column sep=large]
  F \arrow[r, "\iota", hook] \arrow[rd, "p_X \circ \pi|_F"'] & E \arrow[d, "p_E"'] \arrow[r, "\pi"] & X \arrow[ld, "p_X"] \\
                                                             & B.                                   &                    
\end{tikzcd}
\]
Under these hypotheses, we obtain the following fibrational inequality, which is a slight modification of the classical result stated in \eqref{eq:TC(E)_TC(F)_Cat}.
\begin{theorem}
\label{thm:relation among total_base_fibre fibrewise fibration}
Let $\pi\colon E\to X$ be a fibrewise fibration, where $X$ is a fibrewise pointed space, and let $F$ denote the fibre of $\pi$ at $s_X(B)$. 
Then 
$$
    \TCmB(E)+1 
        \leq \left(\TCmB(F)+1\right)\left(\ctB(\XBX)+1\right), \quad \text{ for } m\geq 1.
$$
\end{theorem}

\begin{proof}
Observe that the map $\pi\times_B \pi\colon E\times_B E\to X\times_B X$ is a fibrewise fibration whose fibre over $\hat{s}(B)$ is $F\times_B F$, where $\hat{s}\colon B\to X\times_B X$ is a section of the projection map $\hat{p}\colon X\times_B X\to B$ induced by the section $s_X$ of $p_X$.
More precisely, $\hat{s}(b) = s_{X\times_B X}(b) = (s_X(b), s_X(b))$ and $\hat{p}(x,x') = p_{X\times_B X}(x,x') = p_X(x) = p_X(x')$.

\smallskip
Let $U$ be an open subset of $X\times_B X$ related to $\ctB(X\times_B X)$. 
Then $\iota_U\simeq_B \hat{s}\circ \hat{p}|_U$, where $\iota_U\colon U\hookrightarrow X\times_B X$ is the inclusion map. 
Suppose that $H\colon I_B(U)\to X\times_B X$ is a fibrewise homotopy between $\iota_U$ and $\hat{s}\circ \hat{p}|_U$. 
Then $U' := (\pi\times_B \pi)^{-1}(U)$ is an open subset of $E\times_B E$.
Thus, $H\circ ((\pi\times_B \pi)|_{U'}\times \id)\colon I_B(U')\to X\times_B X$ is a fibrewise homotopy. 
Since $\pi\times_B \pi$ is a fibrewise fibration, there exists a lift $\widetilde{H}\colon I_B(U')\to E\times_B E$ such that the following diagram commutes
\[
\begin{tikzcd}[row sep=0.5in, column sep=1in]
  U' \arrow[d, "\iota_0"', hook] \arrow[rr, "\iota_{U'}", hook]                                                  &                                 & E \times_B E \arrow[d, "\pi \times_B \pi"] \\
  I_B(U') \arrow[r, "(\pi \times_B \pi)|_{U'} \times \mathrm{id}"'] \arrow[rru, "\widetilde{H}", dashed] & I_B(U) \arrow[r, "H"'] & X \times_B X,                             
\end{tikzcd}
\]
where $\iota_0 \colon U' \hookrightarrow I_B(U')$ is the inclusion map given by $\iota_0(e,e') = (e,e',0)$ for $(e,e') \in U'$.
Observe that
$
(\pi\times_B \pi)\circ \widetilde{H}_1
    = H_1 \circ (\pi\times_B \pi)|_{U'} 
    = \hat{s} \circ \hat{p}|_U  \circ (\pi\times_B \pi)|_{U'}
$,
where $\widetilde{H}_1 = \widetilde{H}(-,1)$. It follows that $\widetilde{H}_1\colon U'\to F\times_B F$ is a fibrewise map. 

\smallskip
Let $V$ be an open subset of $F\times_B F$ associated with $\TCmB(F)$.
Then $W_{U,V}: = \widetilde{H}_1^{-1}(V)$ is an open subset $U'$ and hence also an open subset of $E\times_B E$. 
Let $q\colon Q\to W_{U,V}$ be a map from a fibrewise CW-complex $Q$ of dimension $m$. 
Consider the composite map $p \colon Q\to V$ given by $p = \widetilde{H}_1|_{W_{U,V}}\circ q$.
Then there exists a strict section $s \colon Q \to P_B(F)$ such that $\Pi_F\circ s = \iota_V\circ p = \iota_V\circ \widetilde{H}_1|_{W_{U,V}}\circ q$. This gives the following commutative diagram:

\[
\begin{tikzcd}
                                                      &                                                                       & P_B(F) \arrow[d, "\Pi_F"] \arrow[r, "\iota", hook] & P_B(E) \arrow[d, "\Pi_E"] \\
                                                      & U' \arrow[r, "\widetilde{H}_1"]                                      & F \times_B F \arrow[r, "\iota'", hook]             & E \times_B E              \\
Q \arrow[r, "q"] \arrow[rruu, "s", dashed, bend left] & W_{U,V} \arrow[r, "\widetilde{H}_1|_{W_{U,V}}"] \arrow[u, "{\iota_{U,V}}"', hook] & V \arrow[u, "\iota_V"', hook].                      &                          
\end{tikzcd}
\]
By commutativity of the diagram, we have 
$$
    \Pi_E \circ (\iota \circ s)
        =\iota'\circ \Pi_F\circ s
        = \iota'\circ \iota_V\circ \widetilde{H}_1|_{W_{U,V}}\circ q
        = (\iota' \circ \widetilde{H}_1 \circ \iota_{U,V}) \circ q.
$$
Since $\iota'\circ \widetilde{H}_1\simeq_B \iota_{U'}$, it follows that $(\iota' \circ \widetilde{H}_1 \circ \iota_{U,V}) \circ q\simeq_B \iota_{U'}\circ \iota_{U,V}\circ q$. Consequently, $\Pi_E \circ (\iota \circ s)\simeq_B q\simeq_B \iota_{U'}\circ \iota_{U,V}\circ q$. By Remark \ref{rmk:equal_def_secat_homotopy_strict}, we see that $W_{U,V}$ is also associated with $\TCmB(E)$. 

\smallskip
Therefore, if $\TCmB(F) =l$ and $ \ctB(X\times_B X)=k$, then the open covers $\{U_i\}^k_{i=0}$ of $X\times_B X$ related to $\ctB(X\times_B X)$ and $\{V_j\}^l_{j=0}$ of $F\times_B F$ related to $\TCmB(F)$ give rise to an open cover $\{W_{U_i,V_j}\}_{0\leq i\leq k,\,0\leq j\leq l}$ of $E\times_B E$ that is related to $\TCmB(E)$. 
Hence, $\TCmB(X)\leq (l+1)(k+1)-1$.
\end{proof}

\begin{remark}
The result stated in \eqref{eq:TC(E)_TC(F)_Cat} does not extend to the present setting of parametrized $m$-dimensional topological complexity and parametrized $m$-dimensional category. Let $\tau\colon UTS^n\to S^n$ be the fibre bundle with odd $n\geq 3$; see Example \ref{ex:TC unit tangent bundle}. The bundle map $\tau\colon UTS^n\to S^n$ can be regarded as a fibrewise fibration over the trivial base $B = \{*\}$, with fibre $S^{n-1}$. By \cite{Arora_Datta_Daundkar_Dutta}, we have $\TC^{n-1}(S^{n-1}) = 1$ and $\ct_{n-1}(S^n\times S^n) = 0$ for all $n$. As analogous to the Example \ref{ex:TC unit tangent bundle}, we can conclude that $\TC^{n-1}(UTS^n)\geq 2$. Consequently, the inequality $\TC^{n-1}(UTS^n)+1\leq \big(\TC^{n-1}(S^{n-1})+1\big)\big(\ct_{n-1}(S^n\times S^n) + 1\big)$ does not hold.

Further, consider the bundle $S^1\hookrightarrow L(k,1)\xrightarrow{\pi} \mathbb{C}P^1\cong S^2$, where $k\geq 1$. Recall that $L(k,1) = S^3/{\mathbb{Z}_k}$, as discussed in Example \ref{ex:complex line bundle}. In particular, if $k=2$, then $L(k,1)\cong \mathbb{R}P^3$. The map $\pi\colon \mathbb{R}P^3\to S^2$ is a fibrewise fibration over $B = \{*\}$, with fibre $S^1$. By \cite{Arora_Datta_Daundkar_Dutta}, we have $\TC^1(\mathbb{R}P^3) = 3, ~\TC^1(S^1)=1$ and $\ct_1(S^2\times S^2) = 0$. Hence, the inequality $\TC^1(\mathbb{R}P^3)+1\leq \big(\TC^1(S^1)+1\big)\big(\ct_1(S^2\times S^2) + 1\big)$ does not hold.
\end{remark}

\begin{remark}
Suppose that $X$ and $Y$ are fibrant spaces. Then every fibrewise fibration $f : X \to Y$ over $B$ is a Hurewicz fibration.
\end{remark}

\subsection{Dold fibrations}
\hfill\\ \vspace{-0.7em}


Recall that a map $p \colon E \to B$ has the \emph{weak covering homotopy property} (WCHP) with respect to a topological space $X$ if, given any map $f \colon X \to E$ and any homotopy $H \colon X \times I \to B$ satisfying $p \circ f = H_0$,
\[
\begin{tikzcd}
X \arrow[d, "\iota_0"'] \arrow[r, "f"]                         & E \arrow[d, "p"] \\
X \times I \arrow[r, "H"'] \arrow[ru, "\widetilde{H}", dashed] & B               
\end{tikzcd}
\]
there exists a homotopy $\widetilde{H} \colon X \times I \to E$ such that $p \circ \widetilde{H} = H$ and $\widetilde{H}_0$ is vertically homotopic to $f$; that is, there is a homotopy $G \colon X \times I \to E$ from $f$ to $\widetilde{H}_0$ satisfying $p(G(x,t)) = p(f(x)) = H_0(x)$ for all $(x,t) \in X \times I$.

A map $p\colon E\to B$ is called a \emph{Dold fibration} if it satisfies the weak covering homotopy property with respect to every topological space $X$. 
Every Hurewicz fibration is a Dold fibration; however, the converse does not hold in general. Nevertheless, Dold fibrations are characterized up to fibre homotopy by Hurewicz fibrations: a map $p\colon E\to B$ is a Dold fibration if and only if it is fibre homotopy equivalent to a Hurewicz fibration \cite{Dold_Partition}.



A fibrewise space $X$ over $B$ is said to be \emph{weakly fibrant} if the projection map $p_X\colon X\to B$ is a Dold fibration.
A space $B$ is called a \emph{Dold space} if it admits a numerable open cover $\mathcal{U} = \{V_j\}_{j\in J}$ such that each inclusion $V_j \hookrightarrow B$ is null-homotopic. Here, numerable means that there is a locally finite partition of unity $\{\lambda_j\}_{j\in J}$ on $B$ with $\supp \lambda_j\subset V_j$ for every $j\in J$. The class of Dold spaces is quite large. CW complexes, paracompact Hausdorff locally contractible spaces (including paracompact Hausdorff topological manifolds), and Milnor's classifying spaces $BG$ of topological groups $G$ are all examples of Dold spaces.

\begin{lemma}[{\cite[Section 6]{Dold_Partition}}]
\label{lem:Dold_equivalent condition_homotopy equivalence}
Let $f\colon X\to Y$ be a fibrewise map over a Dold space $B$. 
If $X$ and $Y$ are weakly fibrant spaces, then the following conditions are equivalent.   
\begin{enumerate}
\item $f$ is a fibrewise homotopy equivalence.
\item The restriction map over the fibres $f_b\colon X_b\to Y_b$ is an ordinary homotopy equivalence for each $b\in B$.
\end{enumerate}
\end{lemma}

In particular, if $B$ is path connected, it suffices to assume that $f_b$ is a homotopy equivalence for a single point $b\in B$ in condition (2) of Lemma \ref{lem:Dold_equivalent condition_homotopy equivalence} and therefore, we obtain homotopy equivalences for all $b\in B$.

\begin{proposition}
Let a fibrewise pointed space $X$ be weakly fibrant over a Dold space $B$. Suppose that the fibre $X_b$ is an ordinary CW-complex and $B$ is a path connected space. 
If $\TCm(X_b) = 0$ for some $m >\conn(X_b)$, then $X$ is fibrewise contractible.     
\end{proposition}

\begin{proof}
The space $X_b$ is a pointed space with base point $s_X(b)$. By Corollary \ref{cor:TCmB_weakly contractible}, $X_b$ is weakly contractible. Thus, the pointed map $(p_X)_b\colon X_b\to \{b\}$ is a weak homotopy equivalence. Since $X_b$ is a CW-complex, then $p_{X_b}\colon X_b\to \{b\}$ is an ordinary homotopy equivalence by Whitehead's theorem. Consequently, $X$ is fibrewise contractible by Lemma \ref{lem:Dold_equivalent condition_homotopy equivalence}.
\end{proof}

\begin{proposition}
Let $X$ and $Y$ be weakly fibrant spaces over a connected CW-complex $B$. 
If a fibrewise map $f\colon X\to Y$ induces a homotopy equivalence over the fibres $f_b\colon X_b\to Y_b$ for some $b\in B$, then 
\begin{enumerate}
\item $\TCm(X_b) = \TCm(Y_b)$ for all $b\in B$.
\item $\TCmB(X) = \TCmB(Y)$.
\end{enumerate}
\end{proposition}

\section{The pointed parametrized version}
\label{sec:pointed parametrized version}

In this section, we work in the parametrized pointed category and establish several results that parallel those obtained in the fibrewise category in the preceding sections. 
Let $X$ be a fibrewise pointed space with section $s_X\colon B\to X$. 
We say that an open subset $U\subseteq X$ is \emph{fibrewise pointed} if $s_X(B)\subseteq U$. Thus, $U$ inherits the structure of a fibrewise pointed space (ex-space) over $B$ with projection $p_U:= p_X|_U$ and section $s_U:= s_X$.
Throughout this section, we also consider a fibrewise pointed CW-complex $Q$. 
A map $q\colon Q\to U$ is said to be a morphism in $\mathbf{Top}(B)$ if it fits into the following commutative diagram:
\[
\begin{tikzcd}[column sep=0.3in, row sep=0.3in]
                                       & B \arrow[ld, "s_Q"'] \arrow[rd, "s_U"] &   \\
  Q \arrow[rr, "q"] \arrow[rd, "p_Q"'] &                                        & U \arrow[ld, "p_U"] \\
                                       & B                                      &  
\end{tikzcd}
\]

\begin{definition}
Let $f\colon X\to Y$ be a fibrewise pointed map between two fibrewise pointed spaces $X$ and $Y$ over $B$, that is $p_Y\circ f = p_X$ and $f\circ s_X = s_Y$.
For a fixed positive integer $m$, the \emph{parametrized pointed $m$-dimensional sectional category} of $f$, denoted by $\sctmBB(f)$, is the smallest non-negative integer $k$ for which $Y$ admits a fibrewise pointed open cover $\{V_0,\ldots, V_k\}$, where each $V_i$ has the following property: for any fibrewise pointed map $q\colon Q \to V_i$ from a fibrewise pointed CW-complex $Q$ of dimension $m$ to $V_i$, there exists a fibrewise pointed map $s \colon Q\to X$ such that
\begin{equation}
\label{fib_point_sctmBB}
    f\circ s\simeq_B^B \iota_i \circ q,
\end{equation}
where $\iota_i \colon V_i \hookrightarrow Y$ is the inclusion map. 
If no such $k$ exists, then we set $\sctmBB(f) = \infty$.
\end{definition}


\begin{remark}
As in the fibrewise case (non pointed case), when $f\colon X\to Y$ is a fibrewise pointed fibration, the definition of $\sctmBB(f)$ requires strict equality in Equation \eqref{fib_point_sctmBB}.
\end{remark}



The following lemma establishes some fundamental property of $\mathbf{Top}(B)$.
\begin{lemma}\label{lem:wedge_fibrewise pointed CW-complexes}
\begin{enumerate}
\item Let $Q$ be a fibrewise CW-complex over $B$ of dimension $m$. Then $Q\sqcup B$ is a fibrewise pointed CW-complex of dimension $m$. 

\item Let $Q_1$ and $Q_2$ be fibrewise pointed CW-complexes over $B$ of dimensions $m_1$ and $m_2$, respectively. Then their fibrewise wedge $Q_1\vee_B Q_2$ is a fibrewise pointed CW-complex of dimension $\max\{m_1,m_2\}$.
\end{enumerate}
\end{lemma}

\begin{proof}
(1) Let $p_Q\colon Q\to B$ denote the projection map of the fibrewise CW-complex $Q$. We define a projection map $p\colon Q\sqcup B\to B$ by setting $p|_Q = p_Q$ and $p|_B = \id_B$. The section $s\colon B\to Q\sqcup B$ of $p$ is given by the canonical inclusion of $B$ into the second summand. Therefore, $Q\sqcup B$ is a fibrewise pointed space (ex-space) over $B$. We now construct a cellular structure on $Q\sqcup B$ inductively, following Definition \ref{def:fibrewise pointed CW-complex}. The $0$-skeleton is given by $Q_0\sqcup B$, where $Q_0$ denotes the $0$-skeleton of $Q$. Let $\Phi_{\alpha}\colon D^n_{\alpha}\to Q$ be a characteristic map of a $n$-cell in $Q$. The associated attaching map of that $n$-cell in $Q$ is the restriction of $\Phi_{\alpha}$ to the boundary sphere $S^{n-1}_{\alpha}$, namely $\varphi_{\alpha}\colon S^{n-1}_{\alpha}\to Q_{n-1}$. Then $D^n_{\alpha}\sqcup B$ is an ex-space with the projection is given by $p_Q\circ \Phi_{\alpha}$ on $D^n_{\alpha}$ and $\id_B$ on $B$. The section is defined as, similar to that above, the canonical inclusion of $B$ into the second summand.
Therefore, the attaching map $\bar{\varphi}_{\alpha}\colon S^{n-1}_{\alpha}\sqcup B\to Q_{n-1}\sqcup B$ of a pointed $n$-cell $D^n_{\alpha}\sqcup B$ is an ex-map, defined as $\bar{\varphi}_{\alpha}|_{S^{n-1}_{\alpha}} = \varphi_{\alpha}$ and $\bar{\varphi}_{\alpha}|_B = \id_B$. 
Consequently, $Q_n\sqcup B = \big(Q_{n-1}\sqcup B\big)\displaystyle\bigcup_{\bar{\varphi}_{\alpha}} \displaystyle\bigsqcup (D^n_{\alpha}\sqcup B)$. 
It follows that $Q\sqcup B\cong \colim (Q_n\sqcup B)$ is a pointed CW-complex of dimension $m$.

(2) Let $\bar{Q} = Q_1\vee_B Q_2$ denote the fibrewise wedge of $Q_1$ and $Q_2$, as depicted in \eqref{eq:fibrewise wedge}. Then $\bar{Q}$ is a fibrewise pointed space over $B$ (ex-space). We construct its cellular structure inductively, following Definition \ref{def:fibrewise pointed CW-complex}. The $0$-skeleton of $\bar{Q}$ is described as $\bar{Q}_0 = (Q_1)_0\vee_B (Q_2)_0$, where $(Q_1)_0$ and $(Q_2)_0$ denote the zero cells of $Q_1$ and $Q_2$, respectively. Thus, the projection $p_{\bar{Q}_0}\colon \bar{Q}_0\to B$ is given by $p_{\bar{Q}_0}|_{(Q_1)_0} = p_{(Q_1)_0}$ and $p_{\bar{Q}_0}|_{(Q_2)_0} = p_{(Q_2)_0}$. Similarly, the section $s_{\bar{Q}_0}\colon B\to \bar{Q}_0$ is given by $s_{\bar{Q}_0} = \iota_1\circ s_{(Q_1)_0} = \iota_2\circ s_{(Q_2)_0}$, where $\iota_i\colon (Q_i)_0\to \bar{Q}_0$ for $i=1,2$. For the details of the construction, let $X = (Q_1)_0, ~Y=(Q_2)_0$ and take $B$ in the place of $X\times_B Y$ in the Diagram \ref{eq:fibrewise wedge}.

Suppose that an $n$-cell adjacent to the zero cell occurs in at least one of the two complexes $Q_1$ and $Q_2$. Let $\varphi^i_{\alpha_{i_j}}\colon S^{n-1}_{\alpha_{i_j}}\sqcup B\to (Q_i)_0$ denote the attaching maps of the $n$-cells $D^n_{\alpha_{i_j}}\sqcup B$ in $Q_i$ for some $i\in \{1,2\}$. Then the composite $\iota_i\circ \varphi^i_{\alpha_{i_j}}\colon S^{n-1}_{\alpha_{i_j}}\sqcup B\to \bar{Q}_0$ defines the corresponding attaching map for the $n$-cell in $\bar{Q}$. Note that each such composite $\iota_i\circ \varphi^i_{\alpha_{i_j}}$ is a fibrewise pointed map, since $\phi^i_{\alpha_{i_j}}$ is fibrewise pointed map. 
Consequently, we obtain 
\begin{align*}
\bar{Q}_n & = \bar{Q}_0\bigcup_{\iota_i\circ \varphi^i_{\alpha_{i_j}}} \bigsqcup (D^n_{\alpha_{i_j}} \sqcup B)\\
& \cong \big((Q_1)_0 \bigcup_{\varphi^1_{\alpha_{1_j}}} \bigsqcup (D^n_{\alpha_{1_j}}\sqcup B)\big)\vee_B \big((Q_2)_0 \bigcup_{\varphi^2_{\alpha_{2_j}}} \bigsqcup (D^n_{\alpha_{i_j}} \sqcup B)\big)\\
& = (Q_1)_n\vee_B (Q_2)_n.  
\end{align*}
Thus, $\bar{Q}_n$ is the $n$-th skeleton of $\bar{Q}$. Continuing this construction inductively, we obtain a fibrewise pointed CW-complex structure and $\bar{Q}\cong \colim \bar{Q}_n$.
\end{proof}

The following result establishes the monotonicity of fibrewise pointed sectional category. 
\begin{proposition}
\label{prop:monotonicity_sctmBB}
Let $f\colon X\to Y$ be a fibrewise pointed map. 
If $m\geq n$, then 
$$
    \sctnBB(f)\leq \sctmBB(f)\leq \sctBB(f).
$$   
\end{proposition}

\begin{proof}
Let $V$ be a fibrewise pointed open subset of $Y$ associated with $\sctmBB(f)$. Suppose that $q\colon Q\to V$ is a fibrewise pointed map, where $Q$ is a fibrewise pointed CW-complex of dimension $n$. 
Suppose $Q'$ is a fibrewise pointed CW-complex of dimension $m$, with $m\geq n$. 
By Lemma \ref{lem:wedge_fibrewise pointed CW-complexes}(2), $Q\vee_B Q'$ is a fibrewise pointed CW-complex of dimension $m$. 
Consider the fibrewise pointed maps $\iota_1\colon Q\to Q\vee_B Q'$ defined by $\iota_1(a):= \big(a, s_{Q'}(p_Q(a)\big)$  for $a\in Q$, where $s_{Q'}$ and $p_{Q}$ denote the fibrewise section and projection, respectively. 
Moreover, $p_1\colon Q\vee_B Q'\to Q$ is the first coordinate projection. By the assumption on $V$, the composite map $q\circ p_1\colon Q\vee_B Q'\to V$ admits a fibrewise section $s\colon Q\vee_B Q'\to X$ such that $f\circ s\simeq^B_B \iota \circ (q\circ p_1)$, where $\iota\colon V\to Y$ is the inclusion map. This implies that $f\circ (s\circ \iota_1) = (f\circ s)\circ \iota_1\simeq^B_B (\iota\circ q)\circ (p_1\circ \iota_1) = \iota\circ q$. Hence, $s\circ \iota_1\colon Q\to X$ provides a fibrewise pointed section. Thus, $V$ is also associated with $\sctnBB(f)$. Consequently, we get the desired result. 

The remaining inequality follows immediately as in the proof of Proposition \ref{prop:bound_sctmB}. 
\end{proof}



The following result establishes the homotopy invariance of the parametrized pointed $m$-dimensional sectional category. The proof is analogous to that of Proposition \ref{prop:homotopy invariance_sctmB} and is therefore omitted. 

\begin{proposition}\label{prop:homotopy invariance_sctmBB}
Let $f\colon X\to Y$ and $f'\colon X'\to Y'$ be fibrewise pointed maps. 
Suppose $\phi\colon X\to X'$ and $\psi\colon Y\to Y'$ are fibrewise pointed homotopy equivalences such that $\psi\circ f \simeq^B_B f'\circ \phi$. Then $$\sctmBB(f) = \sctmBB(f').$$  
\end{proposition}

\begin{definition}
Let $X$ be a fibrewise pointed space over $B$. The \emph{fibrewise pointed  $m$-category}, denoted by $\ctmBB(X)$, is defined as the smallest integer $k$ for which $X$ admits a fibrewise pointed open cover $\{U_0, \ldots, U_k\}$ such that each $U_i$ has the following property: 
for any fibrewise pointed map $q \colon Q\to U_i$ from a fibrewise pointed CW-complex $Q$ of dimension $m$ to $U_i$, we have 
$$\iota_i\circ q \simeq^B_B s_X\circ \left.p_X\right|_{U_i} \circ q,$$
where $\iota_i \colon U_i \hookrightarrow X$ is the inclusion map.
\end{definition}

The fibrewise pointed $m$-category is the $m$-analogue of the fibrewise pointed LS-category $\ctBB(X)$ introduced by James and Morris \cite{James_Morris_Fibrewise_Category}. Moreover, it can be expressed as the fibrewise pointed sectional category of the section map $s_X\colon B\to X$ of $X$. The proof follows along the same lines as that of Proposition \ref{prop:ctmB_section of s_X}.
\begin{proposition}
\label{prop:ctmBB_section of s_X}
Let $X$ be a fibrewise pointed space over $B$. Then $\sctmBB(s_X) = \ctmBB(X).$
\end{proposition}

We establish a relation between the parametrized pointed $m$-dimensional sectional category and the parametrized pointed $m$-dimensional category. 
The proof is analogous to the parametrized unpointed case, as discussed in Proposition \ref{prop: inequality_sctmB_ctmB} and Proposition \ref{equality_sctmB_ctmB}.

\begin{proposition}
\label{prop:sctmBB_ctmBB relation}
Let $f\colon X\to Y$ be a fibrewise pointed map. 
Then 
$$ 
    \sctmBB(f)\leq \ctmBB(Y).
$$
Moreover, if $X$ is fibrewise pointed contractible, then $\sctmBB(f) = \ctmBB(Y)$.
\end{proposition}

Analogously, we introduce the notion of parametrized pointed $m$-dimensional topological complexity. Let $X$ be a fibrewise pointed space over $B$, and consider the fibrewise pointed path fibration $\Pi_X\colon P_B(X)\to X\times_B X$.
\begin{definition}
The parametrized pointed $m$-dimensional topological complexity $\TCmBB(X)$ is defined by $$\TCmBB(X) := \sctmBB\big(\Pi_X\colon P_B(X)\to X\times_B X\big) \quad \text{ for } m\geq 1.$$
\end{definition}

\subsection{Bounds on parametrized pointed version}
\hfill\\ \vspace{-0.7em}

The following result establishes an explicit relation between the parametrized pointed $m$-dimensional topological complexity and the parametrized pointed $m$-dimensional category. The proof follows the same line of argument as that of Proposition \ref{prop:TCmB_ctmB relation} and is therefore omitted.

\begin{proposition}
Let $X$ be a fibrewise pointed space over $B$. 
For $m\geq 1$, we have
$$
    \ctmBB(X)\leq \TCmBB(X)\leq \ctmBB(X\times_B X).
$$
In addition, if $X$ is a normal space, then $\TCmBB(X)\leq 2 \ctmBB(X)$.
\end{proposition}

In the present setting, we are interested in obtaining a cohomological lower bound for the fibrewise pointed sectional category $\sctmBB(X)$ of a fibrewise pointed space $X$. For this purpose, it is convenient to work with a more manageable version of the fibrewise pointed cohomology ring. We first recall its definition.
\begin{definition}[\cite{Iwase_Sakai_2010}]\label{def:pointed cohomology ring}
Let $X$ be a fibrewise pointed space over $B$. The \emph{fibrewise pointed cohomology ring of $X$} is defined as $H^*_B(X;R):= H^*(X,s_X(B);R)$, where $R$ is an arbitrary coefficient ring. 
\end{definition}



Let $f\colon X\to Y$ be a fibrewise pointed map. 
Then $f\colon (X,s_X(B))\to (Y,s_Y(B))$ induces a ring homomorphism $f^*\colon H^*_B(Y;R)\to H^*_B(X;R)$ in fibrewise pointed cohomology, as defined in Definition \ref{def:pointed cohomology ring}. Next, we extend Proposition \ref{prop:bounds_sctmB} to the fibrewise pointed category $\mathbf{Top}(B)$, as stated in the following result. 

\begin{theorem}
\label{thm:cohomological lower bound sctmBB}
Let $f\colon X\to Y$ be a fibrewise pointed map. 
Suppose there exist cohomology classes $v_0, v_1,\ldots, v_k\in H^*_B(Y;R)$, where $R$ is an arbitrary coefficient ring, such that 
$$
    f^*(v_i) = 0\text{ for }i = 0,\ldots, k
    \quad \text{and} \quad
    v_0\smile v_1\smile \cdots \smile v_k\neq 0\in H^*_B(Y; R).
$$
then 
$$
    \sctmBB(f)\geq k+1 \quad \text{ for all } m\geq \max\{\deg(v_i): i = 0,\ldots,k\}.
$$    
\end{theorem}

\begin{proof}
Assume that $\sctnBB(f) = k$ and $\{V_i\}^k_{i=0}$ is an fibrewise pointed open cover of $Y$ that is related to $\sctnBB(f)$, where $n = \max\{\deg(v_i): i=0,\ldots,k\}.$
For each fix $i$, any fibrewise pointed map $q_i\colon Q\to V_i$ from a fibrewise pointed CW-complex $Q$ of dimension $n$ provides a section $s_i\colon Q\to X$ in $\mathbf{Top}(B)$ such that $f\circ s_i\simeq^B_B \iota_i\circ q$, where $\iota_i\colon V_i\hookrightarrow Y$ is the inclusion map. First, we show that $\iota_i^*(v_i) = 0$ in $H^*(V_i;R)$. By cellular approximation of the pair $(V_i, s_Y(B))$, there is a CW-pair $(Z_i,A_i)$ such that $h_i\colon Z_i\to V_i$ and its restriction $h_i|_{A_i}\colon A_i\to s_Y(B)$ both are weak equivalences; see \cite[Chapter 10, Section 6]{May1999}.

\vspace{0.5em}
\noindent Case-I: Suppose $\dim(Z_i) = n$. Then, by an argument analogous to that used in the proof of Proposition \ref{prop:bound_sctmB}, it follows that $Z_i$ is a fibrewise CW-complex over $B$ with the projection map $p_{V_i}\circ h_i$, where $p_{V_i} = p_Y|_{V_i}$. By Lemma \ref{lem:wedge_fibrewise pointed CW-complexes}(1), $Z_i\sqcup B$ admits the structure of a fibrewise pointed CW-complex over $B$, with dimension $n$. 
The section $s\colon B\to Z_i\sqcup B$ is given by the canonical inclusion of $B$ into the second summand, and the projection $p\colon Z_i\sqcup B\to B$ is defined by $p|_{Z_i} = p_{V_i}\circ h_i$ and $p|_B = \id_B$. Consider the fibrewise pointed map $\bar{h}_i\colon Z_i\sqcup B\to V_i$, defined as $\bar{h}_i|_{Z_i} = h_i$ and $\bar{h}_i|_B = s_Y$. This induces a map $\phi\colon (Z_i, A_i)\to (Z_i\sqcup B, A_i\sqcup B)$, which maps $Z_i$ identically to the first summand in $Z_i\sqcup B$. Therefore, the following diagram commutes:
\begin{equation}\label{dia:relative pair diagram commute}
\begin{tikzcd}[column sep=0.3in, row sep=0.3in]
  (Z_i\sqcup B, A_i\sqcup B) \arrow[rr, "\bar{h}_i", dashed] &                                        & (V_i, s_Y(B)) \\
                & (Z_i, A_i) \arrow[lu, "\phi"']  \arrow[ru, "h_i"]                            &  
\end{tikzcd}
\end{equation}
By the defining property of $\sctnBB(f)$, there exists a section $s_i\colon Z_i\sqcup B\to X$ such that $f\circ s_i\simeq^B_B \iota_i\circ \bar{h}_i$. By the excision theorem, the map $\phi^*$ is an isomorphism. Thus, $\bar{h}_i$ is a weak equivalence, since $h_i$ is a weak equivalence. By the given assumption, we have $\bar{h}_i^*\circ \iota_i^*(v_i) = s_i^*\circ f^*(v_i) = 0$, and it follows that $\iota_i^*(v_i) = 0$.

\vspace{0.5em}
\noindent Case-II: If $\dim(Z_i)> n$, we consider a fibrewise pointed CW-complex $(Z_i)_n\sqcup B$ of dimension $n$, where $(Z_i)_n$ is the $n$-th skeleton of $Z_i$.
The composite map $(Z_i)_n\sqcup B\xhookrightarrow{\iota} Z_i\sqcup B\xrightarrow{\bar{h}_i} V_i$ admits a section and, therefore, satisfies the condition $(\bar{h}_i\circ \iota)^*\circ \iota^*_i(v_i) = 0$. 
Equivalently, $\iota^*(\bar{h}^*_i\circ \iota^*_i(v_i)) = 0$. It follows that $h^*_i\circ \iota^*_i(v_i) = 0$ and so $\iota^*_i(v_i) = 0$, since
the map $\iota^*:H^j(Z_i\sqcup B, A_i\sqcup B; R)\to H^j\big((Z_i)_n\sqcup B, (A_i)_n\sqcup B; R\big)$ is injective for $j\leq n$. Because it fits into the following commutative diagram:
\[
\begin{tikzcd}[column sep=0.3in, row sep=0.3in]
H^j(Z_i\sqcup B, A_i\sqcup B;R) \arrow[d, "\phi^*"'] \arrow[r, "\iota^*"] & H^j\big((Z_i)_n\sqcup B, (A_i)_n\sqcup B;R\big) \arrow[d, "\phi^*_i"] \\
H^j(Z_i,A_i;R) \arrow[r, "\iota^*"']                                      & H^j\big(Z_i)_n, (A_i)_n;R\big),                
\end{tikzcd}
\]
where both maps $\phi^*$ and $\phi^*_i$ are isomorphisms, depicted in \eqref{dia:relative pair diagram commute}.
Moreover, the map $\iota^*\colon H^j(Z_i, A_i;R)\to H^j((Z_i)_n, (A_i)_n;R)$ induced by inclusion $\iota\colon ((Z_i)_n, (A_i)_n)\to (Z_i,A_i)$ is an injection for $j\leq n$. This is done using five lemmas on the cohomology long exact sequences of the two pairs $(Z_i,A_i)$ and $\big((Z_i)_n,(A_i)_n\big)$ associated with inclusion $\iota\colon ((Z_i)_n, (A_i)_n)\to (Z_i,A_i)$.

The exact sequence of cohomology associated with the triple $(Y,V_i,s_Y(B))$ is given by
$$H^*(Y, V_i: R) \xrightarrow{\ j_i^*\ } H^*(Y, s_Y(B);R) \xrightarrow{\iota_i^*} H^*(V_i, s_Y(B);R) \xrightarrow{\ \delta\ } H^{*+1}(Y, V_i;R).$$ There exists a cohomology class $u_i\in H^*(Y,V_i;R)$ such that $j_i^*(u_i) = v_i$, since $v_i\in \ker(\iota^*_i)$. Let $j\colon (Y,s_Y(B))\to (Y,Y)$ denotes the natural inclusion. It follows that $$v_0\smile v_1\smile \cdots \smile v_k = j_0^*(u_0)\smile \cdots \smile j_k^*(u_k) = j^*(u_0\smile \cdots \smile u_k) = j^*(0) = 0,$$ since $u_0\smile \cdots \smile u_k\in H^*(Y, \displaystyle\bigcup^k_{i=0} V_i; R) = H^*(Y, Y;R)$. This contradicts our assumption.
\end{proof}

The following result is a consequence of Theorem \ref{thm:cohomological lower bound sctmBB} and provides a generalization of the corresponding result established in Proposition \ref{prop:bounds_TCmB}. 
Note that $X\times_B X$ is a fibrewise pointed space over $B$ with the projection map $\hat{p}_X \colon X\times_B X\to B$ is given by $\hat{p}_X(x,x'):= p_X(x) = p_X(x')$ and the section map $\hat{s}_X\colon B\to X\times_B X$ by $\hat{s}_X(b):= \left(s_X(b), s_X(b)\right)$. 
In addition, $H^*_B(X\times_B X;R) = H^*\left(X\times_B X, \hat{s}_X(B); R\right)$.

\begin{proposition}
\label{prop:bounds_TCmBB}
Let $X$ be a fibrewise space. Suppose there exist cohomology classes $u_0, \ldots, u_k\in H^*_B(\XBX; R)$ such that $(\Delta_X)^*(u_i) = 0$ for $i=0,\ldots, k$ and $u_0\smile \cdots \smile u_k\neq 0$, where $R$ is an arbitrary coefficient ring. If $m\geq \max\{\deg(u_i): i=0,\ldots,k\}$, then $\TCmBB(X)\geq k+1$. 
\end{proposition}

\subsection{Pointed versus unpointed parametrized version}
\label{subsec:Pointed versus unpointed parametrized version}
\hfill\\ \vspace{-0.7em}

Recall that a \emph{fibrewise well-pointed} space is a fibrewise pointed space $X$ such that the section $s_X \colon B \to X$ is a closed fibrewise cofibration. 
We denote by $\mathbf{Top}_w(B)$ the full subcategory of $\mathbf{Top}(B)$ consisting of fibrewise well-pointed spaces, as discussed in Section \ref{sec:preliminaries}.

The following theorem establishes a comparison between the pointed and unpointed versions of the parametrized $m$-sectional category. It extends the corresponding comparison result proved in \cite[Theorem 4.1]{GC} to the framework considered in this article.

\begin{theorem}\label{thm:relation_sctmBB_sctmB}
Let $f\colon X\to Y$ be a fibrewise pointed map in $\mathbf{Top}_w(B)$ between normal spaces or a closed fibrewise cofibration with $Y$ normal. 
Then 
$$
    \sctmB(f)\leq  \sctmBB(f)\leq \sctmB(f) + 1,
        \quad \text{ for } m\geq 1.
$$  
\end{theorem}

\begin{proof}
Let $V$ be a fibrewise pointed open subset of $Y$ associated with $\sctmBB(f)$, and let $q\colon Q\to V$ be a fibrewise map from a fibrewise CW-complex $Q$. Then $Q\sqcup B$ admits the structure of a fibrewise pointed CW-complex over $B$ by Lemma \ref{lem:wedge_fibrewise pointed CW-complexes}(1). Next, consider a fibrewise pointed map $q'\colon Q\sqcup B\to V$, defined as $q'|_Q = q$ and $q'|_B = s_Y$. By the defining property of $\sctmB(f)$, there exists a section $s'\colon Q\sqcup B\to X$ such that $f\circ s'\simeq^B_B \iota_V\circ q'$. Then $f\circ (s'\circ \iota_1)\simeq^B_B \iota_V\circ (q'\circ \iota_1) =\iota_V\circ q$, where $\iota_1\colon Q\to Q\sqcup B$ is the inclusion map into the first factor. It follows that $V$ is also related to $\sctmB(f)$ and the desired inequality on the left hand side follows.

To obtain the other inequality, first we  replace the given map $f\colon X\to Y$ by a  closed fibrewise cofibration up to fibrewise homotopy, see \cite[Remark 2.7]{GC}.
Indeed, replacing $Y$ with the fibrewise mapping cylinder of $f$, we can assume $f \colon X \hookrightarrow Y$ is a closed fibrewise cofibration with $Y$ normal. Moreover, defining $s_Y := f \circ s_X\colon B\to Y$, we see that $Y$ is a well-pointed space, since $f$ and $s_X$ are closed fibrewise cofibrations. Therefore, the map $f\colon X \hookrightarrow Y$ is replaced up to the fibrewise pointed homotopy equivalence by Proposition \ref{prop:fibrewise pointed map_fibrewise pointed fibration}(iii). By Propositions \ref{prop:homotopy invariance_sctmB} and \ref{prop:homotopy invariance_sctmBB}, it follows that the invariants $\sctmB(f)$ and $\sctmBB(f)$ of the replaced map $f\colon X \hookrightarrow Y$ are coincide with the corresponding invariants of the given map. In particular, $f\colon X \hookrightarrow Y$ is a closed fibrewise pointed cofibration by Proposition \ref{prop:fibrewise pointed map_fibrewise pointed fibration}(ii).


\smallskip
By \cite[Corollary 1.2]{GC}, $X$ is a fibrewise strong deformation retract of an open neighborhood $W$ in $Y$.
Let $r \colon W \to X$ be a fibrewise retraction, and let $G \colon I_B (W) \to W$ be a fibrewise homotopy satisfying
$$
    G(w,0) = w, 
        \quad G(w,1) = \iota\circ r(w),
        \quad \text{and} \quad
        G(x,t) = x
$$
for all $w \in W$, $x \in X$, and $t \in I$, where $\iota\colon X\to W$ is the inclusion map such that $r\circ \iota = \id_X$. We equip $W$ with the fibrewise pointed structure $s_W:= \iota\circ s_X$. Moreover, the map $f\colon X\hookrightarrow Y$ is given by the composite $\iota_W\circ \iota$, where $\iota_W\colon W\to Y$ is the inclusion map. Then $s_W(B) = \iota(s_X(B))\subseteq X\subseteq W$ and $s_Y = f\circ s_X = \iota_W\circ \iota\circ s_X = \iota_W\circ s_W$.
Consequently, both $r$ and $G$ are fibrewise pointed maps, since $r\circ s_W = s_X$ and $G_t\circ s_W = s_W$. Further, the fibrewise pointed homotopy $G$ provides $\iota\circ r\simeq^B_B \id_W$. It follows that
$$
    f \circ r  = \iota_W\circ \iota \circ r\simeq_B^{B} \iota_{W} \colon W \hookrightarrow Y.
$$
In addition, $s_Y(B)\subseteq W$, since $s_Y = \iota_W\circ s_W$. Hence, the pointed open subset $W$ of $Y$ is related to $\sctBB(f)$, and hence also to $\sctmBB(f)$.

\smallskip
Next, assume that $\sctmB(f) = n$. 
Let $\{U_i\}^n_{i=0}$ be an open cover of $Y$ associated with $\sctmB(f)$. 
Set $V_i := U_i \setminus X$ for $i=0,\dots,n$ and $V_{n+1} = W$.
Then $\{V_i\}^{n+1}_{i=0}$ becomes an open cover of $Y$.
By normality of $Y$, there exists an open cover $\{W_i\}^{n+1}_{i=0}$ of $Y$ such that $W_i \subseteq \overline{W}_i \subseteq V_i$ for all $i = 0,\dots,n,n+1$.
Since $W_i \subseteq U_i$, then each open subset $W_i$ is also associated with $\sctmB(f)$ for $i=0,\dots,n$.
Now, consider an open subset of $Y$ by
$$
    \mathcal{W} 
        = W \cap (Y \setminus \overline{W}_0) \cap \dots \cap (Y \setminus \overline{W}_n).
$$
Observe that $\mathcal{W} \cap W_i = \emptyset$ for all $i = 0,\dots,n$ and $X \subseteq \mathcal{W}$.
Next, consider a collection $\{O_i\}_{i=0}^{n+1}$, where the set $O_i$ is the disjoint union $\mathcal{W}\sqcup W_i$ for $i = 0,\dots,n$ and $O_{n+1} = W$.
Thus, the collection $\{O_i\}^{n+1}_{i=0}$ becomes a fibrewise pointed open cover of $Y$, since $s_Y(B) = \iota_W\circ s_W(B) = (\iota_W\circ \iota)\circ s_X(B)\subseteq X\subseteq \mathcal{W}\subseteq O_i$ for $i = 0,\dots,n$.
It remains to show that each open subset $O_i$ of $Y$ is associated with $\sctmBB(f)$ for $i=0,\ldots,n$. Let $q \colon Q \to O_i$ be a fibrewise pointed map from a fibrewise pointed CW-complex $Q$ of dimension $m$.
Since $O_i = W_i \sqcup \mathcal{W}$ and $s_Y(B)\subseteq  \mathcal{W}$, then $s_Q(B)\subseteq q^{-1}(s_Y(B))\subseteq q^{-1}(\mathcal{W})$. Therefore, the preimage $Q' = q^{-1}(W_i)$ is a fibrewise CW-complex of dimension at most $m$ and $Q'' = q^{-1}(\mathcal{W})$ is a fibrewise pointed CW-complex of dimesion at most $m$ with $Q = Q'\sqcup Q''$. Because the characteristic map $\Phi\colon D^n\sqcup B\to Q$ of any pointed $n$-cell $D^n\sqcup B$ is a fibrewise pointed map with $\Phi(B)\subseteq Q''$. If $\Phi(D^n)\subseteq Q''$, then its attaching map $\varphi:S^{n-1}\sqcup B\to (Q'')_{n-1}$ is a fibrewise pointed map. Otherwise, it induces a fibrewise attaching map $\varphi:S^{n-1}\to (Q')_{n-1}$ of the $n$-cell $D^n$ over $B$.
As in the proof of Proposition \ref{prop:monotonicity_parametrized sctmB}, we see that $W_i$ is also related to $\sctkB(f)$ for $k\leq m$. Then the restricted fibrewise map $q|_{Q'} = q' \colon Q' \to W_i$ has a fibrewise section $s \colon Q' \to X$ such that
$$
    f \circ s \simeq_B \iota_i \circ q',
$$
where $\iota_i \colon W_i\to Y$ is the inclusion map.
Let $H_i \colon I_B(Q') \to Y$ be a fibrewise homotopy such that $H_i(y,0) = f\circ s(y)$ and $H_i(y,1) = \iota_i\circ q'(y)$ for all $y \in Q'$.

Consider a fibrewise homotopy $F_i \colon I_B(Q) \to Y$, defined as
$$
F_i(y,t) = 
\begin{cases}
    H_i(y,t) &\text{ for } y \in Q',\\
    \iota_W\circ G(q(y),1-t) &\text{ for } y \in Q''.
\end{cases}
$$
Therefore, $F_i(y,0) = f\circ \sigma(y)$ and $F_i(y,1) = \iota_{O_i}\circ q(y)$ for all $y\in Q$, where $\iota_{O_i}\colon O_i\to Y$ is the inclusion map and $\sigma \colon Q \to X$ is the fibrewise pointed map defined by
$$
\sigma(y) = 
\begin{cases}
    s(y) & \text{ for } y \in Q',\\
    r(q(y)) &  \text{ for } y \in Q''.
\end{cases}
$$
Moreover, for each fix $t\in I$, the map $F_{i,t} = F_i(-,t)\colon Q\to Y$ is pointed, since $s_{Q}(B) \subseteq q^{-1}(\mathcal{W}) = Q''$ and $G$ is pointed.
Indeed, since $q$ and $O_i$ are fibrewise pointed, we have
$$
    q(s_Q(B)) = s_{O_i}(B) = s_W(B) \subseteq \mathcal{W}.
$$
Thus, $f\circ \sigma \simeq_{B}^{B} \iota_{O_i} \circ q$ for $i=0,\ldots,n$. Consequently, the fibrewsie pointed open cover $\{O_i\}^{n+1}_{i=0}$ is associated with $\sctmBB(f)$. Hence, $\sctmBB(f) \leq n+1 = \sctmB(f)+1$.
\end{proof}

The following corollary follows immediately by applying Theorem \ref{thm:relation_sctmBB_sctmB}.
\begin{corollary}
Let $X$ be a fibrewise well-pointed space. 
For $m\geq 1$, the following results hold: 
\begin{enumerate}
    \item If $X$ is normal, then $\ctmB(X)\leq \ctmBB(X)\leq \ctmB(X)+1$.

    \item If $X$ is metrizable and $B$ is Hausdorff, then $\TCmB(X)\leq \TCmBB(X)\leq \TCmB(X) + 1$.
\end{enumerate}   
\end{corollary}


\vspace{.5cm}
\section{Acknowledgement}
The authors would like to express their sincere gratitude to Navnath Daundkar for suggesting the problem and for his valuable input. R.S. Arora would like to acknowledge the support of IISER Pune- IDeaS Scholarship and Siemens-IISER Ph.D. fellowship. G. C. Dutta gratefully acknowledges the financial support provided by the National Board for Higher Mathematics (NBHM) under Grant No. 0204/16(10)/2024 /R\&D-II/6762.
\bibliographystyle{plain} 
\bibliography{references}
\end{document}